\documentclass[11pt]{amsart}
\usepackage[T1]{fontenc}
\usepackage{lmodern}
\usepackage{amsmath,amssymb,mathtools}
\usepackage{microtype}
\usepackage[a4paper,margin=29mm]{geometry}
\usepackage[hidelinks]{hyperref}
\numberwithin{equation}{section}
\newtheorem{theorem}{Theorem}[section]
\newtheorem{proposition}[theorem]{Proposition}
\newtheorem{lemma}[theorem]{Lemma}
\newtheorem{corollary}[theorem]{Corollary}
\theoremstyle{definition}
\newtheorem{definition}[theorem]{Definition}
\theoremstyle{remark}

\newcommand{\dd}{\mathrm d}
\newcommand{\E}{\mathbb E}
\renewcommand{\P}{\mathbb P}
\newcommand{\R}{\mathbb R}
\newcommand{\Z}{\mathbb Z}
\newcommand{\one}{\mathbf 1}
\newcommand{\ip}[2]{\langle #1,#2\rangle}

\def\ar{\!\!\!&}

\def\beqlb{\begin{eqnarray}}\def\eeqlb{\end{eqnarray}}
\def\beqnn{\begin{eqnarray*}}\def\eeqnn{\end{eqnarray*}}

\title[Coexistence for positively correlated symbiotic branching]
{Coexistence for positively correlated symbiotic branching
	in transient dimensions}
\author{Lina Ji}
\address{MSU-BIT-SMBU Joint Research Center of Applied Mathematics, Shenzhen MSU-BIT University, Shenzhen, China.}
\email{jiln@smbu.edu.cn}

\author{Jie Xiong}
\address{Department of Mathematics and Shenzhen International Center for Mathematics,
	Southern University of Science and Technology, Shenzhen 518055, China.}
\email{xiongj@sustech.edu.cn}

\thanks{This work was supported by
	the National Key R\&D Program of China (2022YFA1006102),
	the National Natural Science Foundation of China (12471418), Guangdong Basic and Applied Basic Research Foundation  (2022A1515110986), and Shenzhen National Science Foundation  (20231128093607001).}

\date{\today}
\begin{document}
\begin{abstract}
	We study coexistence for symbiotic branching on $\Z^d$, $d\ge3$, with noise correlation $0<\rho<1$ and finite positive initial masses. If
	$\rho<\cos(2\pi/(d+2))$, coexistence is possible at every branching
	rate $b>0$. If
	$\rho>\cos(2\pi/(d+2))$,
a finite critical rate $b_c(d,\rho)$ separates coexistence from
non-coexistence. We characterize this rate by an entropy of the total
mass and show that $\liminf_{\rho\uparrow1}b_c(d,\rho)\ge b_*$,
where $b_*$ is the survival threshold of the parabolic Anderson model. For single-site initial states, the terminal mass pair converges
	in law as $b\to\infty$ to the point where a planar
	Brownian motion with correlation $\rho$ first hits a coordinate axis.
	For general initial states and every $b_0>b_*$, the terminal
	mass pair converges as $\rho\uparrow1$ to its deterministic value at
	$\rho=1$, uniformly over $b\ge b_0$.
\end{abstract}
\maketitle

\section{Introduction and main results}
\label{sec:introduction}

The symbiotic branching model describes two populations that migrate in space, with the branching rate per unit mass of each type proportional to the local mass of the other. Dawson and Perkins~\cite{DP98} introduced
the mutually catalytic branching model, in which the two branching noises are independent. Etheridge and Fleischmann~\cite{EF04} extended this model by allowing the noises to be correlated. In this paper, we study the model on $\Z^d$ with $d\ge3$, branching rate $b>0$, and noise correlation $\rho\in(0,1)$.
Let $\ell^1_+(\Z^d)$ denote the set of nonnegative summable functions
on $\Z^d$. Given the deterministic initial values
$u_0,v_0\in\ell^1_+(\Z^d)$, the masses $u_t(i)$ and $v_t(i)$
at each site $i\in\Z^d$ evolve according to
\begin{equation}\label{eq:sbm}
	\begin{cases}
		\dd u_t(i)=\Delta u_t(i)\,\dd t+
		\sqrt{b u_t(i)v_t(i)}\,\dd B_t^1(i),\\
		\dd v_t(i)=\Delta v_t(i)\,\dd t+
		\sqrt{b u_t(i)v_t(i)}\,\dd B_t^2(i),
	\end{cases}
\end{equation}
where $\Delta$ is the generator of the rate-one simple random walk, i.e.,
\beqlb\label{Delta}
\Delta f(i)=\frac1{2d}\sum_{j:\,|j-i|=1}\bigl(f(j)-f(i)\bigr)
\eeqlb
with semigroup $P_t$ and transition kernel $p_t(i,j)$.
Moreover, at each site
$i$, $B^1(i)$ and $B^2(i)$ are standard Brownian motions with $[B^1(i)]_t=[B^2(i)]_t=t$ and $[B^1(i),B^2(i)]_t=\rho t.$
The Brownian pairs at distinct sites are independent.

In this model, branching occurs only where both types are present. At such a site, a larger mass of one type increases the branching variance of the other type but does not contribute to its mean growth. For populations with finite initial masses, the expected total mass of each type is therefore constant in time. This alone does not determine whether the two types can coexist, that is, whether both total masses have strictly positive
limits with positive probability. For the model on $\mathbb R$ with $0<\rho<1$, coexistence is impossible for every $b>0$ when the initial densities are continuous and compactly supported, see Blath, D\"oring
and Etheridge~\cite{BDE11}. For a cyclically catalytic super-Brownian motion on $\mathbb R$ with finite initial mass, Fleischmann and Xiong~\cite{FX01} proved that
neighboring types cannot coexist in the long-time limit. See also Dawson and Perkins~\cite{DP98} and Avneri and Mytnik~\cite{AM25}
for related non-coexistence results on the real line, and Dawson
et al.~\cite{DEFMPX02a,DEFMPX02b} for results on global and local
extinction in the plane.

For the lattice model on $\Z^d$ with $\rho = 0$, Dawson and Perkins~\cite{DP98} proved that coexistence is possible if and only if the underlying random walk is transient, that is, if and only if $d\ge3$. The same criterion holds for a mutually catalytic branching particle system on
$\Z^d$ started with a finite, positive number of particles of each type;
see~\cite[Theorem~2.2]{JFM26}.
For the diffusion model, D\"oring and Mytnik~\cite{DM13} extended the
Dawson--Perkins criterion to $-1<\rho<0$.
Thus, throughout the range $-1<\rho\le0$, transience alone guarantees
coexistence, regardless of the branching rate $b>0$. For $\rho=0$ and infinite branching rate, Klenke and
Mytnik~\cite[Theorems~1 and~2 and Remark~3]{KM12} showed that coexistence is impossible in dimensions one and two, whereas in
dimensions $d\ge3$ it is possible when the two types start with
unit masses at two sufficiently distant sites. For $0<\rho<1$,
Blath et al.~\cite{BDE11} showed that coexistence is
impossible in dimensions one and two. For $d\ge3$ and a fixed $\rho\in(0,1)$, it is natural to ask whether coexistence is possible for every $b>0$ or becomes impossible for all sufficiently large $b$.

The parabolic Anderson model (PAM) arises naturally when $\rho=1$
and the two populations start from the same values. In this
case $u_t=v_t=:w_t$, and their common value satisfies
\beqlb\label{PAM}
\mathrm{d}w_t(i)
=\Delta w_t(i)\,\mathrm{d}t
+\sqrt{b}\,w_t(i)\,\mathrm{d}B_t(i),
\qquad i\in\Z^d,
\eeqlb
where the $B(i)$ are independent standard Brownian motions. For background on the parabolic Anderson model on $\Z^d$ driven by Brownian noise, see Carmona and Molchanov~\cite{CM94} and K\"onig~\cite[Section~8.3]{K16}. Take $w_0=\delta_0$, the unit mass at the origin, and write $\overline w_t=\sum_{i\in\Z^d}w_t(i)$. Then $\overline w$ is a nonnegative martingale with an almost sure limit $\overline w_\infty$.
For $d\ge3$, by Gl\"ode and Mytnik~\cite[Theorem~1.5(ii)]{GM24}, there exists a survival threshold $b_*\in(0,\infty)$
such that
\[
\mathbb P(\overline w_\infty>0)>0 \quad\text{if } 0<b<b_*,
\qquad
\mathbb P(\overline w_\infty=0)=1 \quad\text{if } b>b_*.
\]
They obtained this assertion by PAM self-duality from the homogeneous-data result of Greven and den Hollander~\cite{GdH07}.
 Gl\"ode and Mytnik~\cite[Theorem~1.6]{GM24} showed that the same threshold $b_*$ governs coexistence in the symbiotic branching model at $\rho=1$ and $d \ge 3$: coexistence is possible for $0<b<b_*$ and impossible for $b>b_*$, even when the two initial configurations differ. D\"oring and Mytnik~\cite[Conjecture~3.13]{DM12}
 had conjectured that, for each fixed $\rho\in(0,1)$, a finite critical
 branching rate likewise separates coexistence from non-coexistence.
 The questions here are whether such a finite rate exists and how it relates to the PAM threshold.

For $f,g\in\ell^1_+(\Z^d)$ we define
$\overline f:=\sum_{i\in\Z^d} f(i)$ and
$\ip{f}{g}:=\sum_{i\in\Z^d} f(i)g(i)$.
We work with a nonnegative solution of \eqref{eq:sbm} with summable paths,
as in \cite[Propositions~3.1 and~3.2]{BDE11}. The arguments below apply
to every such solution. The two total masses are $\overline u_t=\sum_{i\in\Z^d}u_t(i)$ and $\overline v_t=\sum_{i\in\Z^d}v_t(i).$ Unless otherwise stated, we assume that both initial masses are positive, i.e.,
\begin{equation}\label{eq:initial-positive}
 \overline u_0>0,\qquad \overline v_0>0.
\end{equation}
Let $\overline u_\infty=\lim_{t\to\infty}\overline u_t$ and
$\overline v_\infty=\lim_{t\to\infty}\overline v_t$ be their almost surely finite limits.  We now give the definition of coexistence.
\begin{definition}
	Coexistence is possible if $\P(\overline u_\infty\,\overline v_\infty>0)>0.$
Otherwise, coexistence is impossible.
\end{definition}

We write $\P_{\rho,b}$ and $\E_{\rho,b}$ when the parameters need to be
indicated. The following theorem shows that the critical rate conjectured in
\cite[Conjecture~3.13]{DM12} exists above an explicit correlation
level, whereas below that level coexistence is possible at every finite rate.

\begin{theorem}\label{thm:stability}
Let $d\ge3$ and $u_0,v_0\in\ell^1_+(\Z^d)$ satisfy
\eqref{eq:initial-positive}. For any solution of \eqref{eq:sbm} the
following assertions hold.
\begin{itemize}
\item[\textup{(i)}] If $0<\rho<\cos(2\pi/(d+2))$, then coexistence
is possible for every finite $b>0$.
\item[\textup{(ii)}] Suppose that
$\cos(2\pi/(d+2))<\rho<1$.
\begin{itemize}
\item[\textup{(a)}] There exists a unique critical branching rate
$b_c(d,\rho)\in(0,\infty)$, independent of the initial pair, such that
coexistence is possible for $0<b<b_c(d,\rho)$ and impossible for
$b>b_c(d,\rho)$.
\item[\textup{(b)}] The critical branching rate satisfies $\liminf_{\rho\uparrow1} b_c(d,\rho)\ge b_*.$
\end{itemize}
\end{itemize}
\end{theorem}

Part~\textup{(ii)(a)} proves the conjectured transition of \cite{DM12} for
$\cos(2\pi/(d+2))<\rho<1$.  Part~\textup{(ii)(b)} gives
one direction of the convergence to the PAM threshold predicted
in \cite{DM13}. Proposition~\ref{prop:critical-entropy} characterizes $b_c(d,\rho)$ using only the total mass started from $u_0=v_0=\delta_0$.

To compare the coexistence region with the range of bounded
second moments, recall that the second-moment threshold of the PAM is
\begin{equation}\label{eq:b2-def}
 b_2:=\left(\int_0^\infty p_{2t}(0,0)\,\dd t\right)^{-1}.
\end{equation}
With the random walk normalized to have total jump rate one, $b_2$
agrees with the threshold in \cite[(1.20)]{GdH07} and is positive
for $d\ge3$. Greven and den Hollander conjectured that $b_2<b_*$
for every $d\ge3$, see \cite[Conjecture~1.8]{GdH07}. For $d\ge5$,
Birkner, Greven and den Hollander~\cite[Theorem~1.6 and (1.22)]{BGdH11}
proved this inequality using their quenched large deviation principle~\cite{BGdH10}. Birkner and Sun proved the inequality
for $d\ge4$ in \cite[Theorem~1.3 and Section~1.4]{BS10} and settled
the remaining case $d=3$ in \cite[Theorem~1.2 and p.~262]{BS11}.

For homogeneous initial states, Aurzada and D\"oring~\cite[Proposition~2.3]{AD11}
determined the asymptotic behavior of the second moments at a fixed site.
For summable initial states satisfying \eqref{eq:initial-positive},
a second-moment argument based on Blath et al.~\cite{BDE11} gives coexistence
whenever $b\rho<b_2$. In that range the total masses converge in $L^2$
and $\E[\overline u_\infty\overline v_\infty]\ge\overline u_0\overline v_0>0$. The next result shows that coexistence persists beyond this second-moment criterion for $\rho$ sufficiently close to one.

\begin{corollary}\label{cor:beyond-second-moment}
 Let $d\ge3$ and $b\in(b_2,b_*)$. For all $\rho<1$
sufficiently close to one and every initial pair satisfying
\eqref{eq:initial-positive}, coexistence is possible and
\begin{equation}\label{eqlimit}
 \lim_{t\to\infty}\E_{\rho,b}[\overline u_t^2]
 =\lim_{t\to\infty}\E_{\rho,b}[\overline v_t^2]=\infty .
\end{equation}
\end{corollary}

We next consider the limit $b\to\infty$ for fixed $\rho\in(0,1)$. For initial
states with $u_0(i)v_0(i)=0$ for every $i \in \Z^d$, D\"oring and Mytnik~\cite[Theorem~4.6]{DM12} proved the lattice process converges in law, in the Meyer--Zheng topology, to the symbiotic branching process with infinite branching rate. Here we estimate the
local overlap by summing the smaller mass at each site. When both
populations start at the same site, we also bound the smaller of their
two terminal total masses.

\begin{theorem}\label{thm:large-rates}
Let $\rho\in(0,1)$ and let $u_0,v_0\in\ell^1_+(\Z^d)$ satisfy
\eqref{eq:initial-positive}. For every $t_0>0$,
\beqnn
 \sup_{t\ge t_0}\E_{\rho,b}\!\left[
   \sum_{i\in\Z^d}\bigl(u_t(i)\wedge v_t(i)\bigr)\right]
 = O(b^{-1})\qquad \text{as}\ b\to\infty.
\eeqnn
If $u_0=\overline u_0\delta_z$ and $v_0=\overline v_0\delta_z$ for some $z\in\Z^d$, then $ \E_{\rho,b}[\overline u_\infty\wedge \overline v_\infty]
 = O (\frac{\log b}{b} )$ as $b \rightarrow \infty.$
\end{theorem}

If both populations start at the same site and
$0<\rho<\cos(2\pi/(d+2))$, coexistence is possible for every finite
$b>0$ by Theorem~\ref{thm:stability}\textup{(i)}, although
$\E_{\rho,b}[\overline u_\infty\wedge\overline v_\infty]\to0$ as
$b\to\infty$ by Theorem~\ref{thm:large-rates}. By contrast, for
$\cos(2\pi/(d+2))<\rho<1$, Theorem~\ref{thm:stability}\textup{(ii)(a)} shows that the smaller terminal mass is almost surely zero for every $b>b_c(d,\rho)$, for every initial pair satisfying
\eqref{eq:initial-positive}. For populations started at the same site,
the following result identifies the joint limiting law of
$(\overline u_\infty,\overline v_\infty)$ as $b\to\infty$ for each
fixed $\rho\in(0,1)$.

\begin{corollary}\label{cor:large-exit-law}
Let $u_0=\overline u_0\delta_z$ and $v_0=\overline v_0\delta_z$,
where $z\in\Z^d$ and $\overline u_0,\overline v_0>0$. Let $B:=(B^1, B^2)$ be a planar Brownian
motion started at $(\overline u_0,\overline v_0)$, with standard Brownian increments in
each coordinate and $[B^1,B^2]_t=\rho t$ with $\rho\in(0,1)$. If
$\tau=\inf\{t\ge0:B_t\notin(0,\infty)^2\}$, then
\beqnn
 (\overline u_\infty,\overline v_\infty)\ \Rightarrow\ B_\tau
 \qquad \text{as}\ b\to\infty.
\eeqnn
\end{corollary}

For a single colony without migration and with $\rho=0$, the terminal
mass pair has the quadrant exit distribution of standard planar Brownian
motion started at the initial masses. In this case the identity holds for
every $b>0$; see Klenke and Mytnik~\cite[Section~2, after (2.7)]{KM10}.

When $\rho=1$, the difference of the total masses is constant, i.e.,
$\overline u_t-\overline v_t=\overline u_0-\overline v_0$ for all
$t\ge0$. For $b>b_*$, it follows by \cite[Theorem~1.6(ii)]{GM24} that $(\overline u_\infty,\overline v_\infty)
=\bigl((\overline u_0-\overline v_0)^+, (\overline v_0-\overline u_0)^+\bigr)$ almost surely.
The next result shows that the terminal masses converge to this pair
as $\rho\uparrow1$, uniformly over $b\ge b_0$ for each $b_0>b_*$.

\begin{theorem}\label{thm:strong-endpoint}
Let $u_0,v_0\in\ell^1_+(\Z^d)$ satisfy \eqref{eq:initial-positive}.
For every $b_0>b_*$ and $q\in(0,1)$,
\begin{equation}\label{eq:strong-endpoint-pair}
 \lim_{\rho\uparrow1}\sup_{b\ge b_0}\E_{\rho,b}\!\left[
   |\overline u_\infty-(\overline u_0-\overline v_0)^+|^q+
   |\overline v_\infty-(\overline v_0-\overline u_0)^+|^q\right]=0 .
\end{equation}
\end{theorem}

\medskip
\noindent\textit{Notation.}
Unless otherwise indicated, sums over lattice sites are taken over
$\Z^d$. We write $\mathbf{1}_A$ for the indicator of $A$ and
$\delta_i$ for the unit mass at $i\in\Z^d$. For a function
$f:\Z^d\to\R$, we write $\|f\|_p=(\sum_i|f(i)|^p)^{1/p}$,
$1\le p<\infty$, and $\|f\|_\infty=\sup_i|f(i)|$.
For a random variable $X$, $\|X\|_{L^p}=(\E|X|^p)^{1/p}$.
For continuous local martingales $L,\widetilde L$, we write
$[L,\widetilde L]$ for their quadratic covariation and $[L]=[L,L]$
for the quadratic variation of $L$.

The remainder of the paper is organized as follows.  Section~\ref{sec:pam-moment-upgrade} gives moment estimates for the total masses of the symbiotic branching model and the PAM, including a comparison inequality for their $p$th moments. Section~\ref{sec:mass} proves Theorem~\ref{thm:stability} and Corollary~\ref{cor:beyond-second-moment}. Section~\ref{sec:large-rates} proves Theorems~\ref{thm:large-rates}
and~\ref{thm:strong-endpoint} and Corollary~\ref{cor:large-exit-law}.

\section{Total mass estimates}
\label{sec:pam-moment-upgrade}

 We first estimate the total mass of the symbiotic branching
model \eqref{eq:sbm} on finite time intervals. For the PAM started from $\delta_0$ with $0<b<b_*$, we then obtain a moment bound uniform in time. Finally, Proposition~\ref{prop:pam-comparison} shows that, for $1<p<2$, the $p$th moment of the total mass in the symbiotic branching model is bounded above by the corresponding moment in the PAM.

For the symbiotic branching model \eqref{eq:sbm} with $0<\rho<1$, let $S_t(i)=u_t(i)+v_t(i)$ and
$\overline S_t=\sum_{i\in\Z^d}S_t(i)=\overline u_t+\overline v_t$. We then have the following result.

\begin{lemma}\label{lem:finite-moments}
Let $u_0,v_0\in\ell^1_+(\Z^d)$ be fixed. For every $r>1$ and $T,K>0$, we have
\begin{equation}\label{eq:finite-time-maximal}
 \sup_{\substack{0<b\le K\\0<\rho<1}}
 \E_{\rho,b}\!\left[\sup_{0\le t\le T}\overline S_t^r\right]<\infty .
\end{equation}
\end{lemma}

\begin{proof}
 By \cite[Proposition~3.2]{BDE11}, $\overline u$ and $\overline v$
are continuous nonnegative square-integrable martingales with
	\begin{equation}\label{eq:mass-brackets}
		[\overline u]_t=[\overline v]_t
		=b\int_0^t\ip{u_s}{v_s}\,\dd s,
		\qquad
		[\overline u,\overline v]_t=\rho[\overline u]_t.
	\end{equation}
	Since $\ip{u_s}{v_s}\le\overline u_s\,\overline v_s
		\le\tfrac14\overline S_s^2,$
	it follows from \eqref{eq:sbm} and \eqref{eq:mass-brackets} that
	\begin{equation}\label{eq:sum-bracket-bound}
		\dd[\overline S]_s
		=2b(1+\rho)\ip{u_s}{v_s}\,\dd s
		\le \frac{b(1+\rho)}2\,\overline S_s^2\,\dd s.
	\end{equation}
	Fix $r>1$ and let
	$\sigma_k:=\inf\{t\ge0:\overline S_t\ge k\}$ for $k>\overline S_0$.
	For $\varepsilon>0$, we apply It\^o's formula to
	$(\overline S_{t\wedge\sigma_k}+\varepsilon)^r$.
	By
	\eqref{eq:sum-bracket-bound} and
	$x^2(x+\varepsilon)^{r-2}\le(x+\varepsilon)^r$ for $x\ge0$, one obtains
	\[
	\E_{\rho,b}(\overline S_{t\wedge\sigma_k}+\varepsilon)^r
	\le (\overline S_0+\varepsilon)^r
	+\frac{b(1+\rho)r(r-1)}4
	\int_0^t
	\E_{\rho,b}(\overline S_{s\wedge\sigma_k}+\varepsilon)^r\,\dd s.
	\]
By	Gronwall's inequality and then letting  $\varepsilon\downarrow0$, we have
	\beqnn
		\E_{\rho,b}\overline S_{t\wedge\sigma_k}^{\,r}
		\le \overline S_0^r
		\exp\!\left\{\frac{b(1+\rho)r(r-1)}4\,t\right\}.
	\eeqnn
	Since $\sigma_k\uparrow\infty$ almost surely, Fatou's lemma gives the
	same bound at time $t$. Thus, for $0<b\le K$ and $0<\rho<1$, Doob's
	inequality gives
	\beqnn
	\E_{\rho,b}\!\left[\sup_{0\le t\le T}\overline S_t^r\right]
	\le \left(\frac r{r-1}\right)^r\E_{\rho,b}\overline S_T^r
	\le \left(\frac r{r-1}\right)^r\overline S_0^r
	\exp\!\left\{\frac{ K r(r-1)}2\,T\right\}.
	\eeqnn
	The result follows.
\end{proof}

We next turn to the total mass of the PAM. For $b>0$ and $f\in\ell^1_+(\Z^d)$, let $w^{b,f}$ denote the unique
nonnegative strong solution of \eqref{PAM} with initial state $f$,
see Greven and den Hollander~\cite[Theorem~1.1(a)]{GdH07}. Denote by $\overline w_t^{\,b,f}=\sum_{i\in\Z^d}w_t^{b,f}(i)$ its total mass.  By \cite[Proposition~3.2]{BDE11} with $\rho=1$ and $u_0=v_0=f$,
one sees that $\overline w^{\,b,f}$ is a continuous nonnegative square-integrable martingale with $\E[\overline w_t^{\,b,f}]=\|f\|_1$ for every $t\ge0$.
 We denote its almost surely finite limit by $\overline w_\infty^{\,b,f}$. For each $i\in\Z^d$, the shifted field
 $(w_t^{b,\delta_i}(j+i))_{t\ge0,\,j\in\Z^d}$ solves \eqref{PAM}
 with initial state $\delta_0$ and driving noises $(B(j+i))_{j\in\Z^d}$.
 Since these noises have the same law as $(B(j))_{j\in\Z^d}$,  uniqueness in law together with summation over
 $j$ yields
 \beqlb\label{samelaw}
 (\overline w_t^{\,b,\delta_i})_{t\ge0}
 \overset{\mathrm{law}}{=}
 (\overline w_t^{\,b,\delta_0})_{t\ge0}.
 \eeqlb

\begin{lemma}\label{lem:pam-survival-lp}
For each $0<b<b_*$ there exists $p\in(1,2)$ such that $\E[(\sup_{t\ge0}\overline w_t^{\,b,\delta_0} )^p]
 <\infty.$
\end{lemma}

\begin{proof}
Throughout the proof, write $w=w^{b,\delta_0}$, $\overline w_t=\overline w_t^{\,b,\delta_0}$ and use the same family of Brownian motions for all initial states. By \cite[Theorem~1.5(ii)]{GM24}, we have $\P(\overline w_\infty>0)>0$ since $0<b<b_*$. To deduce the moment bound, we adapt
the discrete-time argument of Junk~\cite[proof of Theorem~2.1]{Junk2022}
to the continuous-time total-mass martingale $\overline w$.
By linearity and pathwise uniqueness of \eqref{PAM}, the difference $\overline w_s^{\,b,f}	-\sum_{|i|\le n} f(i)\,\overline w_s^{\,b,\delta_i}$
	is a nonnegative martingale with initial value $\sum_{|i|>n}f(i)$.
By Doob's maximal inequality, for every $T,\eta>0$,
\beqnn
\P\!\left(
\sup_{0\le s\le T}
\left(
\overline w_s^{\,b,f}
-\sum_{|i|\le n} f(i)\,\overline w_s^{\,b,\delta_i}
\right)>\eta
\right)
\le \frac{1}{\eta}\sum_{|i|>n}f(i)
\longrightarrow 0
\qquad\text{as } n\to\infty .
\eeqnn
By monotonicity in $n$ and the preceding bound applied to each integer
$T\ge1$, we obtain, almost surely,
\begin{equation}\label{eq:pam-mass-superposition}
	\overline w_s^{\,b,f}
	=\sum_{i\in\Z^d} f(i)\,\overline w_s^{\,b,\delta_i}
	\qquad\text{for all }s\ge0.
\end{equation}
Suppose that $\|f\|_1=1$. By concavity of $r\mapsto r\wedge1$ and \eqref{samelaw}, we have $
 \E[\overline w_s^{\,b,f}\wedge1]
 \ge\sum_i f(i)\E[\overline w_s^{\,b,\delta_i}\wedge1]
 =\E[\overline w_s\wedge1].$
Letting $s\to\infty$, one sees that
\beqlb\label{eq:pam-unit-profile-terminal}
 \E[\overline w_\infty^{\,b,f}\wedge1]
 \ge\E[\overline w_\infty\wedge1]=:2\delta>0 .
\eeqlb
 For $L>0$, by convexity of $x\mapsto(x-L)^+$ and
\eqref{eq:pam-mass-superposition}, we have $(\sup_{s\ge0}\overline w_s^{\,b,f}-L )^+
 \le\sum_i f(i)(\sup_{s\ge0}\overline w_s^{\,b,\delta_i}-L)^+.$
Taking expectations and using \eqref{samelaw}, we obtain
\begin{equation}\label{eq:pam-unit-profile-maximum}
 \E\!\left[\left(\sup_{s\ge0}\overline w_s^{\,b,f}-L\right)^+\right]
 \le\E\!\left[\left(\sup_{s\ge0}\overline w_s-L\right)^+\right].
\end{equation}

For $\lambda\ge1$, let
$\tau_\lambda=\inf\{t\ge0:\overline w_t\ge\lambda\}$. On $\{\tau_\lambda<\infty\}$, it follows by continuity that
$\overline w_{\tau_\lambda}=\lambda$. On this event the normalized configuration
$w_{\tau_\lambda}/\lambda$ has unit mass. By the strong Markov
property and linearity, the conditional law of
$\overline w_\infty/\lambda$ is the terminal total-mass law of the PAM
started from $w_{\tau_\lambda}/\lambda$. Thus by
\eqref{eq:pam-unit-profile-terminal}, on $\{\tau_\lambda<\infty\}$,
\beqnn
 2\delta
 \le \E\!\left[\left.
    \frac{\overline w_\infty}{\lambda}\wedge1
    \,\right|\,\mathcal F_{\tau_\lambda}\right]
 \le \delta+
    \P\!\left(\overline w_\infty>\delta\lambda
               \mid\mathcal F_{\tau_\lambda}\right),
\eeqnn
where the last inequality uses $x\wedge1\le\delta+\one_{\{x>\delta\}}$.
Multiplying the resulting conditional probability bound by
$\one_{\{\tau_\lambda<\infty\}}$ and taking expectations, we obtain
\[
 \delta\P\!\left(\sup_{s\ge0}\overline w_s>\lambda\right)
 \le\delta\P(\tau_\lambda<\infty)
 \le\P(\overline w_\infty>\delta\lambda,\,\tau_\lambda<\infty)
 \le\P(\overline w_\infty>\delta\lambda).
\]
Since
$\E\overline w_\infty\le1$ by Fatou's lemma, it follows that
\[
 \E\!\left[\sup_{s\ge0}\overline w_s\right]
 \le 1+\delta^{-1}\int_1^\infty
 \P(\overline w_\infty>\delta\lambda)\,\dd\lambda
 \le 1+\delta^{-2}.
\]
Then by dominated convergence, we have $\E[(\sup_{s\ge0}\overline w_s-L)^+]\rightarrow0$ as $L \rightarrow \infty.$
Now we choose $a>2$ large enough such that
$\E[(\sup_{s\ge0}\overline w_s-a/2)^+]\le1/4$. Since $a>1$,
on $\{\tau_{a\lambda}<\infty\}$ we have
$\tau_{a\lambda}\ge\tau_\lambda$ and hence $
\sup_{s\ge0}\frac{\overline w_{\tau_\lambda+s}}{\lambda}
\ge \frac{\overline w_{\tau_{a\lambda}}}{\lambda}=a.$
It follows that
$\one_{\{\tau_{a\lambda}<\infty\}}
\le \frac{2}{a}
(\sup_{s\ge0}\frac{\overline w_{\tau_\lambda+s}}{\lambda}
-\frac a2)^+$ on $\{\tau_\lambda<\infty\}$. By the strong Markov property and \eqref{eq:pam-unit-profile-maximum}, on $\{\tau_\lambda<\infty\}$, we have
\begin{align*}
 \P(\tau_{a\lambda}<\infty\mid\mathcal F_{\tau_\lambda})
 &\le\frac{2}{a}\,
 \E\!\left[\left.
  \left(\sup_{s\ge0}\frac{\overline w_{\tau_\lambda+s}}{\lambda}
                      -\frac a2\right)^+\,\right|\mathcal F_{\tau_\lambda}\right]
 \le\frac{1}{2a}.
\end{align*}
Since $\tau_1=0$, iteration with $\lambda=1,a,\ldots,a^{n-1}$ gives
$\P(\tau_{a^n}<\infty)\le(2a)^{-n}$.
Choose $1<p<1+\log 2/\log a$, so that $a^{p-1}/2<1$.
By Tonelli's theorem and $\overline w_0=1$,
\beqnn
	\E\!\left[\left(\sup_{s\ge0}\overline w_s\right)^p\right]
	\ar=\ar \int_0^\infty p\lambda^{p-1}
	\P\!\left(\sup_{s\ge0}\overline w_s>\lambda\right)\,\dd\lambda \cr
	\ar\le\ar 1+\sum_{n=0}^\infty \P\!\left(\tau_{a^n} < \infty\right)
	\int_{a^n}^{a^{n+1}} p\lambda^{p-1}\dd\lambda\cr
	\ar\le\ar 1+(a^p-1)\sum_{n\ge0}\left(\frac{a^{p-1}}{2}\right)^n<\infty .
\eeqnn
The result follows.
\end{proof}

We now turn to estimates in finite boxes, for which the branching
rate $b>0$ is arbitrary.
For a finite box $\Lambda\subset\Z^d$, let $\Delta_\Lambda$ be the discrete
Laplacian with zero Dirichlet boundary condition on $\Lambda^c$ as follows
\beqlb\label{DeltaL}
 (\Delta_\Lambda f)(i)
 =\frac1{2d}\sum_{\substack{j\in\Lambda\\ |j-i|=1}}f(j)-f(i),
 \qquad i\in\Lambda.
\eeqlb
For $f\in\R^\Lambda$, let $(w_t^{\Lambda,f}(i))_{t\ge0,\,i\in\Lambda}$ solve
\beqlb\label{wLambda}
\dd w_t^{\Lambda,f}(i)
=(\Delta_\Lambda w_t^{\Lambda,f})(i)\,\dd t
+\sqrt b\,w_t^{\Lambda,f}(i)\,\dd B_t(i)
\eeqlb
with initial value $w_0^{\Lambda,f}(i)=f(i).$ We extend $w_t^{\Lambda,f}$ by zero outside $\Lambda$ and write
$\overline w_t^{\,\Lambda,f}=\sum_{i\in\Lambda}w_t^{\Lambda,f}(i)$
for its total mass.
For $1<p<2$ and $\varepsilon>0$, let
\beqnn
 \Phi_\varepsilon(z):=
 \begin{cases}
  (\varepsilon+z)^p, & z\ge0,\\[4pt]
  \displaystyle\varepsilon^p+
   \frac{p\varepsilon^p}{p-1}\bigl(e^{(p-1)z/\varepsilon}-1\bigr), & z<0 .
 \end{cases}
\eeqnn
One can easily check that  $\Phi_\varepsilon\in C^2(\R),$ $\Phi_\varepsilon'(z)>0$ and $0<\Phi_\varepsilon''(z)\le p(p-1)\varepsilon^{p-2}$ for $z \in \R.$
For $s\ge0$ and $f\in\R^\Lambda$, we define
\beqlb\label{F}
F_s^\Lambda(f):=\E\!\left[\Phi_\varepsilon
\bigl(\overline w_s^{\,\Lambda,f}\bigr)\right].
\eeqlb
Write $\partial_i$ for the partial derivative with respect to $f(i)$,
and interpret $\partial_s$ at $s=0$ as the right derivative. We have the following result.

\begin{lemma}\label{lem:killed-backward}
	The map $(s,f)\mapsto F_s^\Lambda(f)$ is $C^{1,2}$ on
	$[0,\infty)\times\R^\Lambda$ and satisfies
	\begin{equation}\label{eq:killed-pam-backward}
		\partial_s F_s^\Lambda(f)
		=\sum_{i\in\Lambda}(\Delta_\Lambda f)(i)\,\partial_i F_s^\Lambda(f)
		+\frac b2\sum_{i\in\Lambda}f(i)^2\,\partial_{ii}F_s^\Lambda(f).
	\end{equation}
	For every $T>0$, there is a constant $C_{T,b,p}$ depending only on
	$T,b,p$ such that, for $0\le s\le T$, $f\ge0$ and $i\in\Lambda$,
	\begin{equation}\label{eq:comparison-derivative-bounds}
		0\le \partial_i F_s^\Lambda(f)
		\le C_{T,b,p}(\varepsilon+\|f\|_1)^{p-1},
		\qquad
		\partial_{ii}F_s^\Lambda(f)\ge0.
	\end{equation}
\end{lemma}

\begin{proof}
We first estimate the total mass for $f\ge0$. For $i\in\Lambda$, let
$E_t(i)=\exp\{\sqrt b\,B_t(i)-(1+b/2)t\}$. Applying It\^o's formula
to $w_t^{\Lambda,f}(i)/E_t(i)$, we have
\beqnn
 w_t^{\Lambda,f}(i)=E_t(i)f(i)+\frac1{2d}\int_0^t
 \frac{E_t(i)}{E_s(i)}
 \sum_{\substack{j\in\Lambda\\ |j-i|=1}}w_s^{\Lambda,f}(j)\,\dd s.
\eeqnn
Since $f\ge0$ and $E_t(i)/E_s(i)>0$ for $0\le s\le t$, the Picard
iterates of the preceding integral equation, started from zero, are
nonnegative. The kernel is pathwise bounded on each finite time
interval, so the iterates converge uniformly there and
$w_t^{\Lambda,f}(i)\ge0$.
Summing \eqref{wLambda} over $i\in\Lambda$, one can check that
\[
\dd\overline w_t^{\,\Lambda,f}
=-\frac1{2d}
\sum_{\substack{i\in\Lambda,\,j\notin\Lambda\\ |j-i|=1}}
w_t^{\Lambda,f}(i)\,\dd t
+\sqrt b\sum_{i\in\Lambda}w_t^{\Lambda,f}(i)\,\dd B_t(i).
\]
It follows that $\dd[\overline w^{\,\Lambda,f}]_t
=b\sum_{i\in\Lambda}(w_t^{\Lambda,f}(i))^2\,\dd t
\le b (\overline w_t^{\,\Lambda,f})^2\,\dd t.$
For $a>\|f\|_1$, define the stopping time $\tau_a:=\inf\bigl\{t\ge0:\overline w_t^{\,\Lambda,f}\ge a\bigr\}$ with $\inf\varnothing:=\infty.$ Since the boundary drift is nonpositive, by It\^o's formula, we have
\[
 \E\bigl[(\overline w_{t\wedge\tau_a}^{\,\Lambda,f})^4\bigr]
 \le \|f\|_1^4+6b\int_0^t
       \E\bigl[(\overline w_{s\wedge\tau_a}^{\,\Lambda,f})^4\bigr]\,\dd s .
\]
Applying Gronwall's inequality and then Fatou's lemma as $a\uparrow\infty$, we obtain
\begin{equation}\label{eq:killed-pam-unit-moments}
 \sup_{0\le s\le T}\E\bigl[(\overline w_s^{\,\Lambda,f})^4\bigr]
 \le e^{6bT}\|f\|_1^4,\qquad f\ge0 .
\end{equation}

 As in the proof of \eqref{eq:pam-mass-superposition}, for every $f\in\R^\Lambda$, one can check that
\beqlb\label{eq:killed-pam-linearity}
	\overline w_s^{\,\Lambda,f}
	=\sum_{j\in\Lambda} f(j)\,\overline w_s^{\,\Lambda,\delta_j}.
\eeqlb
Substituting \eqref{eq:killed-pam-linearity} into \eqref{F}, we obtain $
F_s^\Lambda(f)
=\E [\Phi_\varepsilon (
\sum_{k\in\Lambda}f(k)\,\overline w_s^{\,\Lambda,\delta_k})].$
Differentiating the right-hand side first with respect to $f(i)$
and then with respect to $f(j)$, we have
\beqnn
 \partial_i F_s^\Lambda(f)
  =\E\!\left[\Phi_\varepsilon'(\overline w_s^{\,\Lambda,f})\,
               \overline w_s^{\,\Lambda,\delta_i}\right]\quad \text{and} \quad
 \partial_{ij} F_s^\Lambda(f)
 =\E\!\left[\Phi_\varepsilon''(\overline w_s^{\,\Lambda,f})\,
       \overline w_s^{\,\Lambda,\delta_i}\,
       \overline w_s^{\,\Lambda,\delta_j}\right].
\eeqnn
To justify differentiation under the expectation, note that
$\Phi_\varepsilon'$ has at most linear growth and $\Phi_\varepsilon''$
is bounded. By \eqref{eq:killed-pam-linearity} and the mean value
theorem, for $0<|h|\le1$,
\beqnn
\left|
\frac{\Phi_\varepsilon(\overline w_s^{\,\Lambda,f+h\delta_i})
	-\Phi_\varepsilon(\overline w_s^{\,\Lambda,f})}{h}
\right|
 &\le C_{\varepsilon,p}
\bigl(1+|\overline w_s^{\,\Lambda,f}|
+\overline w_s^{\,\Lambda,\delta_i}\bigr)
\overline w_s^{\,\Lambda,\delta_i}
\eeqnn
and
\beqnn
	\left|
	\frac{\Phi_\varepsilon'(\overline w_s^{\,\Lambda,f+h\delta_j})
		-\Phi_\varepsilon'(\overline w_s^{\,\Lambda,f})}{h}
	\right|\overline w_s^{\,\Lambda,\delta_i}
	 \le \|\Phi_\varepsilon''\|_\infty\,
	\overline w_s^{\,\Lambda,\delta_j}\,
	\overline w_s^{\,\Lambda,\delta_i}.
\eeqnn
By \eqref{eq:killed-pam-unit-moments} and
\eqref{eq:killed-pam-linearity}, both right-hand sides of the above are bounded
in $L^2$ on compact sets of $(s,f)$, which allows us to let $h\to0$ under the
expectation. Since the integrands are
pathwise continuous in $(s,f)$, the same bounds yield joint continuity
of $F^\Lambda$, $\partial_iF^\Lambda$ and $\partial_{ij}F^\Lambda$.
For $f\ge0$, one sees that $\partial_iF_s^\Lambda(f)\ge0$
and $\partial_{ii}F_s^\Lambda(f)\ge0$. As $p<4$, by \eqref{eq:killed-pam-unit-moments} we have $\|\overline w_s^{\,\Lambda,f}\|_{L^p}
 \le\|\overline w_s^{\,\Lambda,f}\|_{L^4}
 \le e^{3bT/2}\|f\|_1$ for $0\le s\le T.$
Since $\Phi_\varepsilon'(z)=p(\varepsilon+z)^{p-1}$ for $z\ge0$, by
 H\"older's inequality and this bound for $f$ and $\delta_i$,
\[
 \partial_i F_s^\Lambda(f)
 \le p\|\varepsilon+\overline w_s^{\,\Lambda,f}\|_{L^p}^{p-1}
       \|\overline w_s^{\,\Lambda,\delta_i}\|_{L^p}
 \le C_{T,b,p}(\varepsilon+\|f\|_1)^{p-1}.
\]
The constant $C_{T,b,p}$ is independent of $\Lambda$, $i$ and $\varepsilon$.

It remains to differentiate $F_s^\Lambda(f)$ with respect to $s$.
For $h>0$, by the Markov property, $F_{s+h}^\Lambda(f)
=\E [F_s^\Lambda(w_h^{\Lambda,f})].$
Keeping $s$ fixed and applying It\^o's formula to the map
$g\mapsto F_s^\Lambda(g)$ along $w^{\Lambda,f}$, we obtain
\beqnn
	\frac{F_{s+h}^\Lambda(f)-F_s^\Lambda(f)}{h}
	\ar=\ar\frac1h\int_0^h \E\!\left[
	\sum_{i\in\Lambda}(\Delta_\Lambda w_v^{\Lambda,f})(i)\,
	\partial_iF_s^\Lambda(w_v^{\Lambda,f})\right.\cr
	\ar\ar \hspace{38mm}\left.
	+\frac b2\sum_{i\in\Lambda}\bigl(w_v^{\Lambda,f}(i)\bigr)^2
	\partial_{ii}F_s^\Lambda(w_v^{\Lambda,f})
	\right]\dd v\cr
	\ar\rightarrow\ar \sum_{i\in\Lambda}(\Delta_\Lambda f)(i)\,\partial_iF_s^\Lambda(f)
	+\frac b2\sum_{i\in\Lambda}f(i)^2\,\partial_{ii}F_s^\Lambda(f)
\eeqnn
as $h\downarrow0$. For $s>0$, the same argument with $s-h$ in place of $s$ gives the
	left derivative, which proves \eqref{eq:killed-pam-backward}. Then $F^\Lambda$ is $C^{1,2}$. The result follows.
\end{proof}

For $f\in\ell^1_+(\Z^d)$, let $f|_\Lambda=(f(i))_{i\in\Lambda}$
and couple $w^{\Lambda,f|_\Lambda}$ with $w^{b,f}$ using the same
Brownian motions on $\Lambda$. On $\Lambda$, the integral equation for $w^{b,f}$ contains an
additional nonnegative term from migration into $\Lambda$ from
$\Lambda^c$. Since the kernel is nonnegative, by the iteration used
in the proof of Lemma~\ref{lem:killed-backward}, one can check that $w_t^{\Lambda,f|_\Lambda}(i)\le w_t^{b,f}(i)$ for any $i\in\Lambda$ and $t \ge 0.$ Summing over
$\Lambda$ and using the monotonicity of $\Phi_\varepsilon$ yields,
for every $T\ge0$,
\begin{equation}\label{eq:killed-full-pam-bound}
 F_T^\Lambda(f|_\Lambda)
 \le \E\bigl[\Phi_\varepsilon(\overline w_T^{\,b,f})\bigr]
 = \E\bigl[(\varepsilon+\overline w_T^{\,b,f})^p\bigr].
\end{equation}

 We now apply the finite-box estimates to compare
$\overline S_t$ with the total mass of the PAM started from
$S_0=u_0+v_0$ at the same branching rate $b$. By \eqref{eq:sbm}, we obtain
\beqnn
\dd S_t(i)=(\Delta S_t)(i)\,\dd t
+\sqrt{b\,u_t(i)v_t(i)}
\bigl(\dd B_t^1(i)+\dd B_t^2(i)\bigr).
\eeqnn
The Brownian pairs at distinct sites are independent, so
$[S(i),S(j)]_t=0$ for $i\ne j$. At each site $i$,
\begin{equation}\label{eq:sum-local-variance}
	\frac{\dd[S(i)]_t}{\dd t}
	=2b(1+\rho)u_t(i)v_t(i)
	\le 4b\,u_t(i)v_t(i)\le bS_t(i)^2.
\end{equation}
The upper bound $bS_t(i)^2$ is precisely the variance coefficient
of the PAM at mass $S_t(i)$.

 For $\rho=1$, Gl\"ode and Mytnik~\cite[Proposition~2.2(i)]{GM24}
proved the corresponding comparison for every nonnegative,
nondecreasing convex function of the total mass. Their proof uses the
comparison theorem of Greven, Klenke and Wakolbinger~\cite{GKW02}
via an approximation argument.
For integer moments, a related comparison follows from the moment
duality, see \cite[Remark~2.8 and Lemma~3.3]{BDE11}.
The following proposition gives the total-mass comparison for
$0<\rho<1$ and $1<p<2$.

\begin{proposition}\label{prop:pam-comparison}
Let $w=w^{b,S_0}$ be the PAM started from $S_0=u_0+v_0$.
For every $1<p<2$ and $T\ge0$, we have $\E[(\overline S_T)^p ]
 \le \E[(\overline w_T)^p].$
\end{proposition}

\begin{proof}
	The assertion is immediate for $T=0$. Let $T>0$, $1<p<2$ and
	$0<\varepsilon\le1$ be fixed.
	For a finite box $\Lambda\subset\Z^d$, write
	$S_t|_\Lambda=(S_t(i))_{i\in\Lambda}$. Recall that $F_s^\Lambda$ is defined by \eqref{F}. By It\^o's formula and \eqref{eq:killed-pam-backward}, we obtain
\beqlb\label{ITO}
\dd F_{T-t}^\Lambda(S_t|_\Lambda)
\ar=\ar
\Biggl[-\partial_sF^\Lambda
+\sum_{i\in\Lambda}(\Delta S_t)(i)\,\partial_iF^\Lambda
+b(1+\rho)\sum_{i\in\Lambda}
u_t(i)v_t(i)\,\partial_{ii}F^\Lambda\Biggr]\dd t\cr
\ar\ar\quad
+\sum_{i\in\Lambda}\sqrt{b\,u_t(i)v_t(i)}\,
\partial_iF^\Lambda
\bigl(\dd B_t^1(i)+\dd B_t^2(i)\bigr)\cr
\ar=\ar
\Biggl[\sum_{i\in\Lambda}
\bigl((\Delta S_t)(i)-(\Delta_\Lambda(S_t|_\Lambda))(i)\bigr)
\,\partial_iF^\Lambda\cr
\ar\ar\qquad
+\frac b2\sum_{i\in\Lambda}
\bigl(2(1+\rho)u_t(i)v_t(i)-S_t(i)^2\bigr)
\,\partial_{ii}F^\Lambda\Biggr]\dd t\cr
\ar\ar\quad
+\sum_{i\in\Lambda}\sqrt{b\,u_t(i)v_t(i)}\,
\partial_iF^\Lambda
\bigl(\dd B_t^1(i)+\dd B_t^2(i)\bigr),
\eeqlb
where all derivatives of $F^\Lambda$ are evaluated at
$(T-t,S_t|_\Lambda)$. By \eqref{DeltaL} and \eqref{eq:comparison-derivative-bounds}, the first drift term satisfies
\beqlb\label{eq:incoming-mass-bound}
0\ar\le\ar
\sum_{i\in\Lambda}
\bigl((\Delta S_t)(i)-(\Delta_\Lambda(S_t|_\Lambda))(i)\bigr)
\,\partial_iF^\Lambda =
\frac1{2d}\sum_{j\notin\Lambda}S_t(j)
\sum_{\substack{i\in\Lambda\\|i-j|=1}}\partial_iF^\Lambda
\cr
\ar\le\ar
C_{T,b,p}(\varepsilon+\overline S_t)^{p-1}
\sum_{j\notin\Lambda}S_t(j),
\eeqlb
since each $j\notin\Lambda$ has at most $2d$ neighbours in $\Lambda$.
On the other hand, the second drift term is nonpositive by \eqref{eq:sum-local-variance} and
	$\partial_{ii}F^\Lambda\ge0$.
Moreover, the expected quadratic variation of the stochastic integral is
\beqnn
		 2b(1+\rho)\,\E\int_0^T\sum_{i\in\Lambda}u_t(i)v_t(i)
		\bigl(\partial_iF_{T-t}^\Lambda(S_t|_\Lambda)\bigr)^2\,\dd t
	 \le C_{T,b,p}\int_0^T
		\E\bigl[(\varepsilon+\overline S_t)^{2p-2}
		\overline S_t^2\bigr]\,\dd t
		<\infty.
	\eeqnn
 Since
	$F_0^\Lambda(S_T|_\Lambda)
	=(\varepsilon+\sum_{i\in\Lambda}S_T(i))^p$,
	by the above,  \eqref{eq:killed-full-pam-bound}, \eqref{ITO}
	and \eqref{eq:incoming-mass-bound}, it follows that
	\beqlb\label{eq:comparison-box-error}
		\E\left(\varepsilon+\sum_{i\in\Lambda}S_T(i)\right)^p
		\ar\le\ar F_T^\Lambda(S_0|_\Lambda)
		+C_{T,b,p}\int_0^T
		\E\!\left[(\varepsilon+\overline S_t)^{p-1}
		\sum_{j\notin\Lambda}S_t(j)\right]\dd t\cr
		\ar\le\ar \E(\varepsilon+\overline w_T)^p + C_{T,b,p}\int_0^T
		\E\!\left[(\varepsilon+\overline S_t)^{p-1}
		\sum_{j\notin\Lambda}S_t(j)\right]\dd t.
	\eeqlb
	As $\Lambda\uparrow\Z^d$, the sum $\sum_{j\notin\Lambda}S_t(j)$
	decreases to zero. By Lemma~\ref{lem:finite-moments}, the integral in \eqref{eq:comparison-box-error} tends to zero by dominated convergence. We thus obtain $
	\E(\varepsilon+\overline S_T)^p
	\le \E(\varepsilon+\overline w_T)^p.$
The result follows by letting
	$\varepsilon\downarrow0$ and using dominated convergence.
\end{proof}

\section{Proofs of Theorem~\ref{thm:stability} and Corollary~\ref{cor:beyond-second-moment}}
\label{sec:mass}

Throughout this section, we assume $0<\rho<1$. After proving Theorem~\ref{thm:stability} and
	Corollary~\ref{cor:beyond-second-moment}, we characterize the critical
	branching rate $b_c(d,\rho)$ in terms of the entropy of the total mass.

For $0<\rho<1$, define
\begin{equation}\label{eq:harmonic-function}
	H_\rho(x,y)
	:=\operatorname{Im}\!\left[(x+e^{\mathrm i\theta_\rho}y)^{p_\rho}\right],
	\qquad x,y\ge0,\quad x+y>0,
\end{equation}
where
\begin{equation}\label{eq:critical-moment-exponent}
	\theta_\rho:=\arccos(-\rho),\qquad
	p_\rho:=\frac{\pi}{\theta_\rho}\in(1,2).
\end{equation}
Since $0<\rho<1$, we have $\theta_\rho=\arccos(-\rho)\in(\pi/2,\pi)$.
We use the principal branch of the complex power and set $H_\rho(0,0)=0$. For similar definitions of $H_\rho$, see \cite[proof of Theorem~5.1]{BDE11} and \cite[(3.17)]{DM12}.

\begin{lemma}\label{lem:harmonic-derivatives}
	For $x,y>0$, both $\partial_xH_\rho(x,y)$ and $\partial_yH_\rho(x,y)$
	lie in $[0,p_\rho(x+y)^{p_\rho-1}]$. At the boundary, $
	\partial_yH_\rho(1,0)=\partial_xH_\rho(0,1)=p_\rho\sin\theta_\rho.$ Moreover, we have $(\partial_{xx}+2\rho\,\partial_{xy}+\partial_{yy})H_\rho=0$
	and
	\beqnn
		xy\bigl((\partial_xH_\rho)^2
		+2\rho\,\partial_xH_\rho\,\partial_yH_\rho
		+(\partial_yH_\rho)^2\bigr)
		\ge \frac{p_\rho^2(1+\rho)}{2}\,H_\rho(x,y)^2 .
	\eeqnn
\end{lemma}

\begin{proof}
	For $x,y>0$, let $z=x+e^{\mathrm i\theta_\rho}y$ and write
	$z=|z|e^{\mathrm i\varphi}$, where $0<\varphi<\theta_\rho$.
	By differentiating \eqref{eq:harmonic-function}, we have
	\beqlb\label{eq1204}
 (\partial_xH_\rho,\partial_yH_\rho)(x,y)
=p_\rho |z|^{p_\rho-1}
\bigl(\sin((p_\rho-1)\varphi),
\sin((p_\rho-1)\varphi+\theta_\rho)\bigr).
	\eeqlb
	Since $0<(p_\rho-1)\varphi<\pi-\theta_\rho<\pi/2$ and
	$\theta_\rho<(p_\rho-1)\varphi+\theta_\rho<\pi$ by \eqref{eq:critical-moment-exponent}, we have $	0<\sin((p_\rho-1)\varphi)<\sin\theta_\rho$ and $0<\sin((p_\rho-1)\varphi+\theta_\rho)<\sin\theta_\rho.$ Since $|z|\le x+y$, both $\partial_xH_\rho(x,y)$ and
	$\partial_yH_\rho(x,y)$ lie in $[0,p_\rho(x+y)^{p_\rho-1}]$.
	Taking $\varphi=0$ at $(1,0)$ and $\varphi=\theta_\rho$ at $(0,1)$
	gives
	\beqnn
	\partial_yH_\rho(1,0)=\partial_xH_\rho(0,1)=p_\rho\sin\theta_\rho.
	\eeqnn

	Differentiating once more, we obtain
	\beqnn
	(\partial_{xx}+2\rho\,\partial_{xy}+\partial_{yy})H_\rho
	=p_\rho(p_\rho-1)\operatorname{Im}\!\left[
	z^{p_\rho-2}
	\bigl(1+2\rho e^{\mathrm i\theta_\rho}+e^{2\mathrm i\theta_\rho}\bigr)
	\right]=0,
	\eeqnn
	since the factor in parentheses equals
	$2e^{\mathrm i\theta_\rho}(\rho+\cos\theta_\rho)=0$.

By \eqref{eq1204} and $\rho=-\cos\theta_\rho$, we have
\beqnn
(\partial_xH_\rho)^2
+2\rho\,\partial_xH_\rho\,\partial_yH_\rho
+(\partial_yH_\rho)^2
=p_\rho^2|z|^{2p_\rho-2}\sin^2\theta_\rho.
\eeqnn
Since $H_\rho(x,y)=|z|^{p_\rho}\sin(p_\rho\varphi)$ and
\beqnn
x\sin\theta_\rho=|z|\sin(\theta_\rho-\varphi),
\qquad y\sin\theta_\rho=|z|\sin\varphi,
\eeqnn
we obtain
\beqnn
\frac{xy\bigl((\partial_xH_\rho)^2
	+2\rho\,\partial_xH_\rho\,\partial_yH_\rho
	+(\partial_yH_\rho)^2\bigr)}{H_\rho(x,y)^2}
=p_\rho^2\frac{\sin\varphi\,\sin(\theta_\rho-\varphi)}
{\sin^2(p_\rho\varphi)}.
\eeqnn
Since $p_\rho\theta_\rho=\pi$, the fraction is symmetric about
$\varphi=\theta_\rho/2$. Notice that $v\mapsto v\cot v$ is decreasing
on $(0,\pi/2)$. Then for $0<\varphi<\theta_\rho/2$,
\beqnn
\frac{\dd}{\dd\varphi}
\log\frac{\sin(\theta_\rho/2-\varphi)}{\cos(p_\rho\varphi)}
=p_\rho\cot\bigl(p_\rho(\theta_\rho/2-\varphi)\bigr)
-\cot(\theta_\rho/2-\varphi)\le0.
\eeqnn
 Comparing the ratio with its value at $\varphi=0$, we have $\sin(\theta_\rho/2-\varphi)
\le \sin(\theta_\rho/2)\cos(p_\rho\varphi).$
Consequently,
\beqnn
\sin\varphi\,\sin(\theta_\rho-\varphi)
=\sin^2(\theta_\rho/2)-\sin^2(\theta_\rho/2-\varphi)
\ge \sin^2(\theta_\rho/2)\sin^2(p_\rho\varphi).
\eeqnn
It follows that
\beqnn
\frac{xy\bigl((\partial_xH_\rho)^2
	+2\rho\,\partial_xH_\rho\,\partial_yH_\rho
	+(\partial_yH_\rho)^2\bigr)}{H_\rho(x,y)^2} \ge p_\rho^2 \sin^2(\theta_\rho/2) = \frac{ p_\rho^2 (1 + \rho)}{2}.
\eeqnn
The result follows.
\end{proof}

 The coexistence criterion below also follows from the Brownian
 time-change representation in \cite[Lemma~3.14]{DM12} and the
 exit-point moment criterion in \cite[Theorem~5.1]{BDE11}.
 For the related exit-time estimate for planar Brownian motion in a wedge,
 see Spitzer~\cite{S58}.
 We give a proof using \(H_\rho\), since the same harmonic function
 will also be used in the proof of Theorem~\ref{thm:stability}\textup{(i)}.

\begin{proposition}\label{prop:harmonic-criterion}
Suppose $\overline u_0,\overline v_0>0$. If
\begin{equation}\label{eq:critical-moment-bound}
 \sup_{t\ge0}\E\overline S_t^{p_\rho}<\infty,
\end{equation}
then coexistence is possible.
\end{proposition}

\begin{proof}
 By \cite[Proposition~3.2]{BDE11}, $\overline u$ and
$\overline v$ are continuous square-integrable martingales
with quadratic variations and covariation given by \eqref{eq:mass-brackets}.
Moreover, for $0<\varepsilon\le1$, by It\^o's formula and \eqref{eq:mass-brackets},
\beqnn
	\ar\ar H_\rho(\overline u_t+\varepsilon,\overline v_t+\varepsilon)
	-H_\rho(\overline u_0+\varepsilon,\overline v_0+\varepsilon)\\
	\ar\ar \quad =\int_0^t
	\partial_x H_\rho(\overline u_s+\varepsilon,\overline v_s+\varepsilon)
	\,\dd\overline u_s
	+\int_0^t
	\partial_y H_\rho(\overline u_s+\varepsilon,\overline v_s+\varepsilon)
	\,\dd\overline v_s\\
	\ar\ar\qquad+\frac12\int_0^t
	\bigl[(\partial_{xx}+2\rho\,\partial_{xy}+\partial_{yy})H_\rho\bigr]
	(\overline u_s+\varepsilon,\overline v_s+\varepsilon)
	\,\dd[\overline u]_s .
\eeqnn
By Lemma~\ref{lem:harmonic-derivatives}, the last integral vanishes. Hence
$\bigl(H_\rho(\overline u_t+\varepsilon,\overline v_t+\varepsilon)\bigr)_{t\ge0}$
is a local martingale. For $x,y\ge0$ with $x+y>0$, let $x+e^{\mathrm i\theta_\rho}y=re^{\mathrm i\varphi}$,
	where $r>0$ and $0\le\varphi\le\theta_\rho$. Then $H_\rho(x,y)=r^{p_\rho}\sin(p_\rho\varphi).$ Since $p_\rho\theta_\rho=\pi$ by \eqref{eq:critical-moment-exponent},
$H_\rho$ is positive in the open quadrant and vanishes on the axes. Moreover,
\begin{equation}\label{eq:harmonic-growth}
 0\le H_\rho(x,y)\le |x+e^{\mathrm i\theta_\rho}y|^{p_\rho}
 =(x^2+y^2-2\rho xy)^{p_\rho/2}\le(x+y)^{p_\rho}.
\end{equation}
For $T<\infty$, by the above and Doob's
inequality, one sees that
\[
 \E\!\left[\sup_{t\le T}
 H_\rho(\overline u_t+\varepsilon,\overline v_t+\varepsilon)^{2/p_\rho}\right]
 \le \E\!\left[\sup_{t\le T}(2+\overline S_t)^2\right]
 \le 4\,\E(2+\overline S_T)^2<\infty .
\]
Since $2/p_\rho>1$, the process $(H_\rho(\overline u_t+\varepsilon,\overline v_t+\varepsilon) )_{0\le t\le T}$
is a true martingale. By continuity of $H_\rho$ and dominated convergence, letting
$\varepsilon\downarrow0$, for $0\le s\le t$, we have $
\E\!\left[H_\rho(\overline u_t,\overline v_t)\mid\mathcal F_s\right]
=H_\rho(\overline u_s,\overline v_s),$
which shows that $H_\rho(\overline u_t,\overline v_t)$ is also a martingale.

By \eqref{eq:critical-moment-bound}, Doob's
inequality and monotone convergence, we obtain
\beqnn
 \E\sup_{t\ge0}\overline S_t^{p_\rho}
 \le\left(\frac{p_\rho}{p_\rho-1}\right)^{p_\rho}
       \sup_{t\ge0}\E\overline S_t^{p_\rho}<\infty .
\eeqnn
By the above and \eqref{eq:harmonic-growth},
	$0\le H_\rho(\overline u_t,\overline v_t)
	\le \sup_{s\ge0}\overline S_s^{p_\rho}\in L^1$.
	Hence it follows from dominated convergence and the martingale property that
\begin{equation}\label{eq:harmonic-terminal-identity}
	\E H_\rho(\overline u_\infty,\overline v_\infty)
	=\lim_{t\to\infty}\E H_\rho(\overline u_t,\overline v_t)
	=H_\rho(\overline u_0,\overline v_0)>0.
\end{equation}
Since $H_\rho(x,y)>0$ exactly when $xy>0$, \eqref{eq:harmonic-terminal-identity}
implies $\P(\overline u_\infty\,\overline v_\infty>0)>0$.
\end{proof}

\begin{proof}[Proof of Theorem~\ref{thm:stability}\textup{(i)}]
By Proposition~\ref{prop:harmonic-criterion}, it suffices to prove
\eqref{eq:critical-moment-bound}.
Let $t>0$ and $i\in\Z^d$. For $0\le s\le t$, we apply the mild
formulation of \eqref{eq:sbm}, as given in
\cite[Proposition~3.1, (3.1)]{BDE11}. Since $P_{s-r}P_{t-s}=P_{t-r}$ for $0\le r\le s$,
it follows that
\beqlb\label{mild}
(P_{t-s}u_s)(i)=(P_tu_0)(i)
+\sum_{j\in\Z^d}\int_0^s
p_{t-r}(i,j)\sqrt{b\,u_r(j)v_r(j)}\,\dd B_r^1(j).
\eeqlb
The corresponding identity for $v$, with $B^2$ in place of $B^1$,
follows from \cite[(3.2)]{BDE11}. Then the processes
$(P_{t-s}u_s)(i)$ and $(P_{t-s}v_s)(i)$, $0\le s\le t$, are continuous
local martingales with the same quadratic variation. Its density at
time $s$ is $b\sum_j p_{t-s}(i,j)^2 u_s(j)v_s(j),$
and the density of their quadratic covariation is $\rho$ times this
quantity. As in the proof of Proposition~\ref{prop:harmonic-criterion},
we consider $ H_\rho((P_{t-s}u_s)(i)+\varepsilon,
(P_{t-s}v_s)(i)+\varepsilon)$.
	Let $t>0$, $i\in\Z^d$ and $0<\varepsilon\le1$ be fixed. By It\^o's formula, for $0\le s\le t$,
	\beqnn
		\ar\ar H_\rho\bigl((P_{t-s}u_s)(i)+\varepsilon,
		(P_{t-s}v_s)(i)+\varepsilon\bigr)
		-H_\rho\bigl((P_tu_0)(i)+\varepsilon,
		(P_tv_0)(i)+\varepsilon\bigr)\cr
		\ar\ar\quad =\sum_j\int_0^s p_{t-r}(i,j)\sqrt{b\,u_r(j)v_r(j)}\,
		\partial_xH_\rho\,\dd B_r^1(j)\cr
		\ar\ar\qquad+\sum_j\int_0^s p_{t-r}(i,j)\sqrt{b\,u_r(j)v_r(j)}\,
		\partial_yH_\rho\,\dd B_r^2(j)\cr
		\ar\ar\qquad+\frac b2\int_0^s
		\left(\sum_j p_{t-r}(i,j)^2u_r(j)v_r(j)\right)
		\bigl(\partial_{xx}H_\rho+2\rho\,\partial_{xy}H_\rho
		+\partial_{yy}H_\rho\bigr)\,\dd r,
	\eeqnn
	where all derivatives are evaluated at
	$\bigl((P_{t-r}u_r)(i)+\varepsilon,(P_{t-r}v_r)(i)+\varepsilon\bigr)$.
	Both coordinates are positive, so the last integrand vanishes by
	Lemma~\ref{lem:harmonic-derivatives}. Hence $(H_\rho((P_{t-s}u_s)(i)+\varepsilon,
	(P_{t-s}v_s)(i)+\varepsilon))_{0\le s\le t}$
	is a local martingale.
 By \eqref{eq:harmonic-growth} and
$(P_{t-s}S_s)(i)\le\overline S_s$,
\[
 \sup_{0\le s\le t}
 H_\rho\bigl((P_{t-s}u_s)(i)+\varepsilon,
             (P_{t-s}v_s)(i)+\varepsilon\bigr)
 \le \bigl(2+\sup_{0\le s\le t}\overline S_s\bigr)^{p_\rho} .
\]
By Lemma~\ref{lem:finite-moments}, for each $\varepsilon\in(0,1]$, the process $(H_\rho((P_{t-s}u_s)(i)+\varepsilon,\, (P_{t-s}v_s)(i)+\varepsilon))_{0\le s\le t}$ is a true martingale on $[0,t]$.
And thus $(H_\rho((P_{t-s}u_s)(i),(P_{t-s}v_s)(i)))_{0\le s\le t}$
is also a martingale. In particular,
\[
 \E H_\rho(u_t(i),v_t(i))
 = H_\rho((P_tu_0)(i),(P_tv_0)(i))\le ((P_tS_0)(i))^{p_\rho} .
\]
By the local central limit theorem for the rate-one continuous-time
simple random walk on $\Z^d$~\cite[Theorem~2.1.3, (2.9)]{LL10}, $
\sup_{i,j\in\Z^d} p_t(i,j) \le C_d(1+t)^{-d/2}$ for $t \ge 0$.
 Since $\sum_{i\in\Z^d}(P_t f)(i)=\sum_{i\in\Z^d}f(i)$ for every
 $f\in\ell^1_+(\Z^d)$, by the above, we obtain
\[
 \sum_i \E H_\rho(u_t(i),v_t(i)) \le \sum_i ((P_tS_0)(i))^{p_\rho}
 \le \overline S_0\,\|P_tS_0\|_\infty^{p_\rho-1}
 \le C_{d,\rho}\overline S_0^{p_\rho}(1+t)^{-d(p_\rho-1)/2}.
\]

Now we show that
\beqlb\label{eqH}
xy(x+y)^{p_\rho-2}\le C_\rho H_\rho(x,y),
\qquad x,y\ge0,\quad x+y>0.
\eeqlb
In fact, for $x,y>0$, set $t=y/(x+y)$, so that
$(x,y)=(x+y)(1-t,t)$. By homogeneity, $
\frac{H_\rho(x,y)}{xy(x+y)^{p_\rho-2}}
=\frac{H_\rho(1-t,t)}{t(1-t)}.$
The ratio on the right is positive and continuous for $0<t<1$.
Since $H_\rho$ vanishes on the axes, its tangential derivatives there vanish as well. By Lemma~\ref{lem:harmonic-derivatives}, the two
endpoint limits of the ratio are therefore $\partial_yH_\rho(1,0)=\partial_xH_\rho(0,1)=p_\rho\sin\theta_\rho>0$.   Hence the ratio is bounded
away from zero, which proves \eqref{eqH} for $x,y>0$.
On the axes both sides vanish.
Notice that $p_\rho-2<0$ and $S_s(i)\le\overline S_s$. By \eqref{eqH}, we have
$(\overline S_s+\varepsilon)^{p_\rho-2}u_s(i)v_s(i)
 \le C_\rho H_\rho(u_s(i),v_s(i))$.
Using $\ip{u_s}{v_s}\le\overline S_s^2/4$, the quadratic variation
in \eqref{eq:sum-bracket-bound}, and the moment bound \eqref{eq:finite-time-maximal},
It\^o's formula yields
\begin{align*}
 \E(\overline S_T+\varepsilon)^{p_\rho}
 &= (\overline S_0+\varepsilon)^{p_\rho}+b(1+\rho)p_\rho(p_\rho-1)
     \int_0^T\E\!\left[(\overline S_s+\varepsilon)^{p_\rho-2}
                          \ip{u_s}{v_s}\right]\dd s \\
 &\le (\overline S_0+\varepsilon)^{p_\rho}+C_{d,\rho}b\,\overline S_0^{p_\rho}
           \int_0^\infty (1+s)^{-d(p_\rho-1)/2}\,\dd s .
\end{align*}
Since $\rho<\cos(2\pi/(d+2))$ is equivalent to $d(p_\rho-1)/2>1$,
the integral on the right-hand side is finite. Letting
$\varepsilon\downarrow0$ yields \eqref{eq:critical-moment-bound}.
The result follows from Proposition~\ref{prop:harmonic-criterion}.
\end{proof}
	For $K>\overline S_0$, let $\tau_K=\inf\{t\ge0:\overline S_t\ge K\}.$ Moreover, we define
\beqlb\label{AT}
A_T=\int_0^T\sum_i p_s(0,i)^{p_\rho}\,\dd s.
\eeqlb
Then we have the following result.
\begin{lemma}\label{lem:stopped-occupation-limit}
	Suppose that $d\ge3$, $\cos(2\pi/(d+2))<\rho<1$ and $b>0$.
	Then $A_T\asymp T^{1-d(p_\rho-1)/2}$ as $T\to\infty$, and
	\[
	\lim_{T\to\infty}\frac1{A_T}
	\E\int_0^{T\wedge\tau_K}\sum_i H_\rho(u_s(i),v_s(i))\,\dd s
	=
	\E\bigl[H_\rho(\overline u_\infty,\overline v_\infty);
	\,\tau_K=\infty\bigr].
	\]
\end{lemma}

\begin{proof}
	By \cite[Theorem~2.1.3, (2.9)]{LL10},
	for $s\ge1$, we have $\sup_i p_s(0,i)\le C_d s^{-d/2}$ and $\inf_{|i|\le\sqrt{s}}p_s(0,i)\ge c_d s^{-d/2}.$
	Since $\sum_i p_s(0,i)=1$ and the ball $\{i:|i|\le\sqrt{s}\}$
	contains at least $c_d s^{d/2}$ sites, it follows that
	\[
	c_{d,\rho}s^{-d(p_\rho-1)/2}
	\le \sum_i p_s(0,i)^{p_\rho}
	\le C_{d,\rho}s^{-d(p_\rho-1)/2}.
	\]
	The assumption $\rho>\cos(2\pi/(d+2))$ implies $d(p_\rho-1)/2<1$. By the above and \eqref{AT}, one sees that $A_T\asymp T^{1-d(p_\rho-1)/2}$ as
	$T\to\infty$.

	We next consider the heat semigroup acting on deterministic initial
	pairs. For $f\in\ell^1_+(\Z^d)$, by linearity, we have
	\beqlb\label{eq:v3-heat-profile}
		\|P_sf-\overline f P_s\delta_0\|_1
		\le \sum_i f(i)\,\|P_s\delta_i-P_s\delta_0\|_1
		\longrightarrow0
	\eeqlb
as $s \rightarrow \infty$.	Indeed, couple the walks started at $i$ and $0$ coordinate by coordinate, running each pair independently until the two coordinates meet and together thereafter. By one-dimensional recurrence, all	coordinates couple in finite time almost surely. Hence $\|P_s\delta_i-P_s\delta_0\|_1\to0$ as $s \rightarrow \infty$ for each $i$, and \eqref{eq:v3-heat-profile} holds by dominated convergence.

	Let $f,g\in\ell^1_+(\Z^d)$. It follows by homogeneity that
	\[
	H_\rho\bigl(\overline f p_s(0,i),\overline g p_s(0,i)\bigr)
	=p_s(0,i)^{p_\rho}H_\rho(\overline f,\overline g).
	\]
	By the above, \eqref{eq:v3-heat-profile}, Lemma~\ref{lem:harmonic-derivatives} and  the mean value theorem, for $s\ge1$, we have
\beqnn
	\ar\ar \sum_i\left|H_\rho((P_sf)(i),(P_sg)(i))
	-p_s(0,i)^{p_\rho}H_\rho(\overline f,\overline g)\right|\cr
	\ar\ar\quad =\sum_i\left|H_\rho((P_sf)(i),(P_sg)(i))
	-H_\rho(\overline f\,p_s(0,i),\overline g\,p_s(0,i))\right|\cr
\ar\ar\quad \le p_\rho\sum_i
	\Bigl((P_s(f+g))(i)\vee
	\bigl((\overline f+\overline g)p_s(0,i)\bigr)\Bigr)^{p_\rho-1}\cr
	\ar\ar\qquad\qquad\times
	\Bigl(|(P_sf)(i)-\overline f\,p_s(0,i)|
	+|(P_sg)(i)-\overline g\,p_s(0,i)|\Bigr)\cr
	\ar\ar\quad \le p_\rho\Bigl((\overline f+\overline g)\sup_{j,k}p_s(j,k)\Bigr)^{p_\rho-1}
	\Bigl(\|P_sf-\overline f P_s\delta_0\|_1
	+\|P_sg-\overline g P_s\delta_0\|_1\Bigr)\cr
	\ar\ar\quad\le C_{d,\rho}\,s^{-d(p_\rho-1)/2}
	(\overline f+\overline g)^{p_\rho-1}
	\Bigl(\|P_sf-\overline f P_s\delta_0\|_1
	+\|P_sg-\overline g P_s\delta_0\|_1\Bigr)\rightarrow 0
\eeqnn
as $s \rightarrow \infty$. It follows that
\beqnn
	\frac{\sum_i H_\rho((P_sf)(i),(P_sg)(i))}
	{\sum_i p_s(0,i)^{p_\rho}}
	\longrightarrow H_\rho(\overline f,\overline g)
	\eeqnn
	as $s \rightarrow \infty$.
Since $\dd A_s=\sum_i p_s(0,i)^{p_\rho}\,\dd s$ and $A_T\to\infty$,
it is easy to see that
\beqlb\label{AT1}
\lim_{T\to\infty}\frac1{A_T}
\int_0^T\sum_i H_\rho((P_sf)(i),(P_sg)(i))\,\dd s
=H_\rho(\overline f,\overline g).
\eeqlb
By the proof of Theorem~\ref{thm:stability}\textup{(i)}, for every fixed $t>0$ and $i\in\Z^d$, the process $(H_\rho((P_{t-s}u_s)(i),(P_{t-s}v_s)(i)))_{0\le s\le t}$
	is a martingale for every $0<\rho<1$.
	Stopping at $t\wedge\tau_K$, summing over $i$ and integrating over
	$0\le t\le T$, we obtain
	\beqlb\label{eq12041}
 \ar\ar\E\int_0^{T\wedge\tau_K}\sum_i H_\rho(u_t(i),v_t(i))\,\dd t\cr
 \ar\ar \quad=\int_0^T\sum_i H_\rho((P_tu_0)(i),(P_tv_0)(i))\,\dd t\cr
 \ar\ar \qquad-\E\!\left[\int_0^{T-\tau_K}\sum_i
 H_\rho((P_su_{\tau_K})(i),(P_sv_{\tau_K})(i))\,\dd s;\ \tau_K\le T\right].
 \eeqlb
	Divide both sides by $A_T$. The first term on the right converges to
	$H_\rho(\overline u_0,\overline v_0)$ by \eqref{AT1}.
	On $\{\tau_K<\infty\}$, for all $T>\tau_K$,
	\beqnn
	0\le 1-\frac{A_{T-\tau_K}}{A_T}
	=\frac1{A_T}\int_{T-\tau_K}^T\sum_i p_s(0,i)^{p_\rho}\,\dd s
	\le \frac{\tau_K}{A_T}\longrightarrow0
	\eeqnn
	as $T\to\infty$,
	since $\sum_i p_s(0,i)^{p_\rho}\le1$ and $A_T\to\infty$.
	Hence, on $\{\tau_K<\infty\}$, it follows from the above and \eqref{AT1} that
	\beqlb\label{eq12042}
		\ar\ar\frac{1}{A_T}\int_0^{T-\tau_K}\sum_i
		H_\rho\bigl((P_su_{\tau_K})(i),(P_sv_{\tau_K})(i)\bigr)\,\dd s\cr
		\ar\ar\quad=
		\frac{A_{T-\tau_K}}{A_T}
		\left(\frac{1}{A_{T-\tau_K}}\int_0^{T-\tau_K}\sum_i
		H_\rho\bigl((P_su_{\tau_K})(i),(P_sv_{\tau_K})(i)\bigr)\,\dd s\right) \rightarrow H_\rho(\overline u_{\tau_K},\overline v_{\tau_K})
	\eeqlb
	as $T \rightarrow \infty.$ On $\{\tau_K\le T\}$, we have $\overline S_{\tau_K}=K$. Hence, by
	 \eqref{eq:harmonic-growth} and Young's inequality,
	 \beqnn
	 \sum_i H_\rho\bigl((P_su_{\tau_K})(i),(P_sv_{\tau_K})(i)\bigr)
	 \le \|P_sS_{\tau_K}\|_{p_\rho}^{p_\rho}
	 \le K^{p_\rho}\sum_i p_s(0,i)^{p_\rho},
	 \eeqnn
	 and then
	 \[
	 0\le \frac1{A_T}\int_0^{T-\tau_K}\sum_i
	 H_\rho\bigl((P_su_{\tau_K})(i),(P_sv_{\tau_K})(i)\bigr)\,\dd s
	 \le K^{p_\rho}\frac{A_{T-\tau_K}}{A_T}
	 \le K^{p_\rho}.
	 \]
	 By dominated convergence, \eqref{AT1}, \eqref{eq12041} and \eqref{eq12042}, we obtain
	\beqlb\label{eq12043}
		\ar\ar \lim_{T\to\infty}\frac1{A_T}
		\E\int_0^{T\wedge\tau_K}\sum_i H_\rho(u_s(i),v_s(i))\,\dd s\cr
		\ar\ar\qquad =H_\rho(\overline u_0,\overline v_0)
		-\E\bigl[H_\rho(\overline u_{\tau_K},\overline v_{\tau_K});
		\,\tau_K<\infty\bigr].
	\eeqlb
	Finally, by the proof of
	Proposition~\ref{prop:harmonic-criterion},
	$H_\rho(\overline u_{t\wedge\tau_K},\overline v_{t\wedge\tau_K})$
	is a martingale bounded by $K^{p_\rho}$. Letting $t\to\infty$,
	\beqnn
		H_\rho(\overline u_0,\overline v_0)
		=\E\bigl[H_\rho(\overline u_{\tau_K},\overline v_{\tau_K});
		\,\tau_K<\infty\bigr] +\E\bigl[H_\rho(\overline u_\infty,\overline v_\infty);
		\,\tau_K=\infty\bigr].
	\eeqnn
	The result follows by the above and \eqref{eq12043}.
\end{proof}

\begin{lemma}\label{lem:large-rate-noncoexistence}
Suppose that $d\ge3$ and $\cos(2\pi/(d+2))<\rho<1$. Let
\begin{equation}\label{eq:sufficient-large-rate}
 b^*(d,\rho):=\frac{4}{(1+\rho)(1+2/d-p_\rho)}.
\end{equation}
If $b>b^*(d,\rho)$, then coexistence is impossible for every initial
pair $u_0,v_0\in\ell^1_+(\Z^d)$ satisfying \eqref{eq:initial-positive}.
\end{lemma}

\begin{proof}
The assumption on $\rho$ is equivalent to $p_\rho<1+2/d$.
Fix $b>b^*(d,\rho)$. By \eqref{eq:sufficient-large-rate} we can choose $r$ such that
\beqlb\label{r}
1+\frac{4}{b p_\rho(1+\rho)}<r<\frac{1+2/d}{p_\rho}.
\eeqlb
We first use the lower bound on $r$ to estimate the time integral of
$H_\rho(u_s(i),v_s(i))^r$. For $K>\overline S_0$, recall that $\tau_K = \inf\{t\ge0:\overline S_t\ge K\}.$ Let $i\in\Z^d$ and $0<\varepsilon\le1$ be fixed. By It\^o's formula and \eqref{eq:sbm}, we have
\beqlb\label{Hr}
	\ar\ar \E H_\rho\bigl(u_{t\wedge\tau_K}(i)+\varepsilon,
	v_{t\wedge\tau_K}(i)+\varepsilon\bigr)^r
	-H_\rho\bigl(u_0(i)+\varepsilon,v_0(i)+\varepsilon\bigr)^r\cr
	\ar\ar\quad =\E\int_0^{t\wedge\tau_K}
	\Bigl((\Delta u_s)(i)\,\partial_x H_\rho^r
	+(\Delta v_s)(i)\,\partial_y H_\rho^r\Bigr)\,\dd s\cr
	\ar\ar\qquad+\frac b2\,\E\int_0^{t\wedge\tau_K}u_s(i)v_s(i)
	\bigl(\partial_{xx}+2\rho\,\partial_{xy}+\partial_{yy}\bigr)
	H_\rho^r\,\dd s ,
\eeqlb
where all derivatives in the integrals are evaluated at
$(u_s(i)+\varepsilon,v_s(i)+\varepsilon)$. Notice that $\partial_xH_\rho^r,\partial_yH_\rho^r\ge0$ by Lemma~\ref{lem:harmonic-derivatives}.
Moreover, $(\Delta u_s)(i)\ge-u_s(i)$ and
$(\Delta v_s)(i)\ge-v_s(i)$. For the migration term, the homogeneity of $H_\rho^r$ gives
\beqlb\label{migration}
	(\Delta u_s)(i)\,\partial_x H_\rho^r
	+(\Delta v_s)(i)\,\partial_y H_\rho^r
	\ar\ge\ar -(u_s(i)+\varepsilon)\,\partial_x H_\rho^r
	-(v_s(i)+\varepsilon)\,\partial_y H_\rho^r\cr
	\ar=\ar -p_\rho r\,H_\rho\bigl(u_s(i)+\varepsilon,
	v_s(i)+\varepsilon\bigr)^r\cr
	\ar\rightarrow\ar -p_\rho r\,H_\rho\bigl(u_s(i),
	v_s(i)\bigr)^r, \qquad \text{as}\ \varepsilon\downarrow0,
\eeqlb
where the derivatives of $H_\rho^r$ in the first line are evaluated
at $(u_s(i)+\varepsilon,v_s(i)+\varepsilon)$. For the branching term, by Lemma~\ref{lem:harmonic-derivatives}, we have
	\beqlb\label{branching}
		\ar\ar \frac b2\,u_s(i)v_s(i)
		\bigl(\partial_{xx}+2\rho\,\partial_{xy}+\partial_{yy}\bigr)H_\rho^r\cr
		\ar\ar \quad=\frac{br(r-1)}2\,u_s(i)v_s(i)\,H_\rho^{r-2}
		\bigl((\partial_xH_\rho)^2
		+2\rho\,\partial_xH_\rho\,\partial_yH_\rho
		+(\partial_yH_\rho)^2\bigr)\cr
		\ar\ar\quad\ge \frac{br(r-1)p_\rho^2(1+\rho)}4\,
		\frac{u_s(i)v_s(i)}
		{(u_s(i)+\varepsilon)(v_s(i)+\varepsilon)}
		H_\rho\bigl(u_s(i)+\varepsilon,v_s(i)+\varepsilon\bigr)^r\cr
		\ar\ar\quad\rightarrow \frac{br(r-1)p_\rho^2(1+\rho)}4\,H_\rho(u_s(i),v_s(i))^r, \qquad \text{as}\ \varepsilon\downarrow0,
	\eeqlb
	where $H_\rho$ and its derivatives in the first two lines are evaluated
	at $(u_s(i)+\varepsilon,v_s(i)+\varepsilon)$.
Applying bounded convergence and Fatou's lemma in
\eqref{Hr}, using \eqref{migration} and \eqref{branching}, we obtain
\begin{align*}
 &\E H_\rho(u_{t\wedge\tau_K}(i),v_{t\wedge\tau_K}(i))^r
       -H_\rho(u_0(i),v_0(i))^r\\
 &\qquad\ge r p_\rho\!\left(\frac{b(r-1)p_\rho(1+\rho)}4-1\right)
       \E\int_0^{t\wedge\tau_K} H_\rho(u_s(i),v_s(i))^r\,\dd s .
\end{align*}
The coefficient is positive by the lower bound on $r$. Since
$\sum_i H_\rho(u_s(i),v_s(i))^r\le \overline S_s^{p_\rho r}$,
summing over $i$ and letting $t\to\infty$ yields
\[
 \E\int_0^{\tau_K}\sum_i H_\rho(u_s(i),v_s(i))^r\,\dd s
 \le C_{b,\rho,r}K^{p_\rho r}.
\]
By \eqref{eq:harmonic-growth},
$H_\rho(u_s(i),v_s(i))^{1/p_\rho}\le S_s(i)$. Since
$\overline S_s\le K$ for $s\le\tau_K$, we have
\[
\E\int_0^{T\wedge\tau_K}\sum_i
H_\rho(u_s(i),v_s(i))^{1/p_\rho}\,\dd s
\le \E\int_0^{T\wedge\tau_K}\overline S_s\,\dd s
\le KT.
\]
By these bounds, \eqref{r} and H\"older's inequality, we obtain
\beqnn
	\ar\ar \E\int_0^{T\wedge\tau_K}\sum_i H_\rho(u_s(i),v_s(i))\,\dd s\cr
	\ar\ar\quad\le
	\left(\E\int_0^{T\wedge\tau_K}\sum_i
	H_\rho(u_s(i),v_s(i))^r\,\dd s\right)^{\frac{p_\rho-1}{p_\rho r-1}}
	\left(\E\int_0^{T\wedge\tau_K}\sum_i
	H_\rho(u_s(i),v_s(i))^{1/p_\rho}\,\dd s
	\right)^{\frac{p_\rho(r-1)}{p_\rho r-1}}\cr
	\ar\ar\quad\le
	\bigl(C_{b,\rho,r}K^{p_\rho r}\bigr)^{\frac{p_\rho-1}{p_\rho r-1}}
	(KT)^{1-\frac{p_\rho-1}{p_\rho r-1}} =o\!\left(T^{1-d(p_\rho-1)/2}\right).
\eeqnn
It follows by the above and Lemma \ref{lem:stopped-occupation-limit} that
\beqnn
\lim_{T\to\infty}\frac1{A_T}
\E\int_0^{T\wedge\tau_K}\sum_i H_\rho(u_s(i),v_s(i))\,\dd s=0
\eeqnn
and then $\E[H_\rho(\overline u_\infty,\overline v_\infty);
\,\tau_K=\infty]=0$ for every $K>\overline S_0.$
By \cite[Proposition~3.2]{BDE11}, $\overline u$ and $\overline v$ are
continuous nonnegative martingales and hence converge almost surely to
finite limits. Thus $\sup_{t\ge0}\overline S_t<\infty$ almost surely,
so $\mathbf{1}_{\{\tau_K=\infty\}}\uparrow1$ almost surely as
$K\uparrow\infty$. Since $H_\rho\ge0$, by monotone convergence, we have $\E H_\rho(\overline u_\infty,\overline v_\infty)=0.$
As $H_\rho$ is strictly positive on $(0,\infty)^2$, it follows that $
\P\bigl(\overline u_\infty>0,\,\overline v_\infty>0\bigr)=0$, which completes the proof.
\end{proof}

By Lemma~\ref{lem:large-rate-noncoexistence}, coexistence is impossible for all sufficiently large $b$ when $\cos(2\pi/(d+2))<\rho<1$. To show that there is a critical branching rate independent of the
initial pair, we next compare different branching rates and initial states. For this comparison, we use a fractional power of the complex pairing in the self-duality formula of Blath et al.~\cite[Lemma~3.5]{BDE11}.

\begin{lemma}\label{lem:rate-order}
	Fix $0<\rho<1$ and $2-p_\rho<q<1$. For any two solutions with the
	same initial pair $(f,g)$ and branching rates $0<b'\le b$, respectively,
	\[
	\E_{\rho,b}[\overline S_T^q]
	\le \E_{\rho,b'}[\overline S_T^q],
	\qquad T\in[0,\infty].
	\]
	For each $b>0$,
	$\E_{\rho,b;f,g}[\overline S_\infty^q]$ is continuous in $(f,g)$
	with respect to the $\ell^1$ sum norm.
\end{lemma}

\begin{proof}
	For $f,g,h,k\in\ell^1_+(\Z^d)$ and $\varepsilon>0$, let $	K_\varepsilon(f,g;h,k)
	=\operatorname{Re}\bigl[(\varepsilon+z(f,g;h,k))^q\bigr],$ with
	\beqnn
	z(f,g;h,k)
	=\sqrt{1-\rho}\,\ip{f+g}{h+k}
	+\mathrm i\sqrt{1+\rho}\,\ip{f-g}{h-k}
	\eeqnn
	using the principal branch. To simplify notation, we write $z=z(f,g;h,k)$ and  $	D_i=\partial_{f(i)f(i)}+2\rho\,\partial_{f(i)g(i)}
	+\partial_{g(i)g(i)}$ for each $i\in\Z^d$.
	Since $(\partial_{f(i)}+\partial_{g(i)})z
		=2\sqrt{1-\rho}\,(h(i)+k(i))$ and $(\partial_{f(i)}-\partial_{g(i)})z=2\mathrm i\sqrt{1+\rho}\,(h(i)-k(i)),$
	we obtain
	\beqlb\label{eq:critical-pair-hessian}
			D_iK_\varepsilon
			\ar=\ar \left[
			\frac{1+\rho}{2}(\partial_{f(i)}+\partial_{g(i)})^2
			+\frac{1-\rho}{2}(\partial_{f(i)}-\partial_{g(i)})^2
			\right]K_\varepsilon\cr
			\ar=\ar 2(1-\rho^2)q(q-1)
			\bigl[(h(i)+k(i))^2-(h(i)-k(i))^2\bigr]
			\operatorname{Re}[(\varepsilon+z)^{q-2}]\cr
			\ar=\ar 8(1-\rho^2)q(q-1)h(i)k(i)
			\operatorname{Re}[(\varepsilon+z)^{q-2}]
			\le0.
		\eeqlb
	The last inequality follows from
	\[
	|(2-q)\arg(\varepsilon+z)|
	\le (2-q)\theta_\rho/2<\pi/2,
	\]
	where the first bound follows from
	$|\operatorname{Im}z|\le\tan(\theta_\rho/2)\operatorname{Re}z$
	and the second from $q>2-p_\rho$. Thus
	$\operatorname{Re}[(\varepsilon+z)^{q-2}]>0$, while $q(q-1)<0$.

	Let $(u,v)$ and $(h,k)$ be independent solutions at rates $b$ and
	$b'$, respectively, with $b\ge b'$. Take $(u_0,v_0)=(f,g)$ and any
	$(h_0,k_0)\in\ell^1_+(\Z^d)\times\ell^1_+(\Z^d)$. Let $
	z_{s,t}=z(u_s,v_s;h_t,k_t)$ and $m(s,t)=\E K_\varepsilon(u_s,v_s;h_t,k_t)$ to simplify notation.
	Extending the bilinear form $z$ to signed inputs, we have by symmetry of $\Delta$
	\[
	z(\Delta u_s,\Delta v_s;h_t,k_t)
	=z(u_s,v_s;\Delta h_t,\Delta k_t).
	\]
	By the above, \eqref{eq:critical-pair-hessian} and It\^o's formula, it follows that
	\[
	\begin{aligned}
		(\partial_s-\partial_t)m(s,t)
		&=\frac{b-b'}2\,\E\sum_i u_s(i)v_s(i)
		(D_iK_\varepsilon)(u_s,v_s;h_t,k_t)\\
		&=4(b-b')(1-\rho^2)q(q-1)\,
		\E\!\left[
		\operatorname{Re}[(\varepsilon+z_{s,t})^{q-2}]
		\sum_i u_s(i)v_s(i)h_t(i)k_t(i)\right]
		\le0.
	\end{aligned}
	\]
	Indeed, one may first truncate the pairing to a finite box. For fixed
	$\varepsilon$, the drift terms are bounded uniformly in the box by
	$C(1+\overline S_s^2(\overline h_t+\overline k_t)^2)$, so
	\eqref{eq:finite-time-maximal} and path continuity justify passage
	to the limit and differentiation under the expectation.
	For $T<\infty$, integration along $(s,T-s)$ gives
	\beqlb\label{m}
	m(T,0)-m(0,T)
	=\int_0^T(\partial_s-\partial_t)m(s,T-s)\,\dd s\le0.
	\eeqlb
  Now take a finite box $\Lambda$ and set
	\[
	h_0=k_0=\frac{\one_\Lambda}{2\sqrt{1-\rho}} \quad \text{and}
	\quad z(u_T,v_T;h_0,k_0)=\sum_{i\in\Lambda}S_T(i).
	\]
	Applying \eqref{m} first at rates $b,b'$ and then with both rates equal to $b'$ gives
	\beqnn
		\E_{\rho,b;f,g}\!\left[
		\left(\varepsilon+\sum_{i\in\Lambda}S_T(i)\right)^q\right]
		 \le \E K_\varepsilon(f,g;h_T,k_T) =
	 \E_{\rho,b';f,g}\!\left[
		\left(\varepsilon+\sum_{i\in\Lambda}S_T(i)\right)^q\right].
	\eeqnn
	Letting $\Lambda\uparrow\Z^d$ and then $\varepsilon\downarrow0$, we obtain $\E_{\rho,b;f,g}[\overline S_T^q]
	\le \E_{\rho,b';f,g}[\overline S_T^q].$

	To compare $(f,g)$ and $(f',g')$, put
	$\delta=\|f-f'\|_1+\|g-g'\|_1$. Use the equal-rate identity at rate
	$b$ with the same process $(h,k)$ for both initial pairs. By \eqref{mild},
	\[
	\E h_T(i)=\E k_T(i)
	=\frac{(P_T\one_\Lambda)(i)}{2\sqrt{1-\rho}}
	\le\frac{1}{2\sqrt{1-\rho}}.
	\]
	Since $|q(\varepsilon+z)^{q-1}|\le q\varepsilon^{q-1}$ on the right
	half-plane,
	\[
	\begin{aligned}
		&\big|\E K_\varepsilon(f,g;h_T,k_T)
		-\E K_\varepsilon(f',g';h_T,k_T)\big|\\
		&\quad\le q\varepsilon^{q-1}
		\E\big|z(f,g;h_T,k_T)-z(f',g';h_T,k_T)\big|\\
		&\quad\le C_{\rho,q}\varepsilon^{q-1}
		\sum_i\bigl(|f(i)-f'(i)|+|g(i)-g'(i)|\bigr)
		\E[h_T(i)+k_T(i)]\\
		&\quad\le C_{\rho,q}\varepsilon^{q-1}\delta .
	\end{aligned}
	\]
	Letting $\Lambda\uparrow\Z^d$ and using
	$0\le(\varepsilon+a)^q-a^q\le\varepsilon^q$ for $a\ge0$, we get
	\[
	\left|\E_{\rho,b;f,g}[\overline S_T^q]
	-\E_{\rho,b;f',g'}[\overline S_T^q]\right|
	\le 2\varepsilon^q+C_{\rho,q}\varepsilon^{q-1}\delta.
	\]
	Taking $\varepsilon=\delta$ when $\delta>0$ gives the bound
	$C_{\rho,q}\delta^q$, uniformly in $T$ and $b$.

	Finally, $1/q>1$ and
	\[
	\sup_{T<\infty}\E_{\rho,b;f,g}
	\bigl[(\overline S_T^q)^{1/q}\bigr]
	=\overline f+\overline g<\infty.
	\]
	Hence $(\overline S_T^q)_{T\ge0}$ is uniformly integrable. Since
	$\overline S_T\to\overline S_\infty$ almost surely, both inequalities
	pass to the limit as $T\to\infty$.
\end{proof}

To detect coexistence using this comparison, define, for $0<r<p_\rho$,
\begin{equation}\label{eq:critical-harmonic-family}
 J_r(x,y)=\frac{\operatorname{Re}\big[(e^{-\mathrm i\theta_\rho/2}x+
                          e^{\mathrm i\theta_\rho/2}y)^r\big]}
                       {\cos(r\theta_\rho/2)},\qquad x,y\ge0.
\end{equation}
It is harmonic for $\partial_{xx}+2\rho\partial_{xy}+\partial_{yy}$,
since $2\cos\theta_\rho+2\rho=0$. It is positive off the origin:
the argument of the complex linear form is at most $\theta_\rho/2$
in absolute value and $r\theta_\rho/2<\pi/2$. Thus by
\eqref{eq:mass-brackets} its positive shifts in both total masses
are nonnegative local martingales. For $2-p_\rho<q<1$ it agrees
with $(x+y)^q$ on the axes and is strictly smaller inside. Indeed,
after division by $(x+y)^q$ it is a positive constant times
$\operatorname{Re}\big[(1+\mathrm i t)^q\big]$, where
$t=\tan(\theta_\rho/2)(y-x)/(x+y)$. This even function is strictly
increasing for $t>0$, since its derivative is
$-q(1+t^2)^{(q-1)/2}\sin((q-1)\arctan t)>0$.
For $0<\varepsilon\le1$ the shifted processes
$J_q(\overline u_t+\varepsilon,\overline v_t+\varepsilon)$ are bounded by
$(2+\sup_t\overline S_t)^q$, integrable by Doob's weak $L^1$
inequality. Taking expectations and letting $t\to\infty$ and
$\varepsilon\downarrow0$ gives
$\E J_q(\overline u_\infty,\overline v_\infty)=J_q(\overline f,\overline g)$.
Consequently, for initial pair $(f,g)$,
\begin{equation}\label{eq:critical-gap}
 D_b(f,g):=\E_{\rho,b;f,g}\overline S_\infty^q-J_q(\overline f,\overline g)
 \ge0,\qquad
 D_b(f,g)>0\ \Longleftrightarrow\ \text{coexistence is possible}.
\end{equation}

\begin{lemma}\label{lem:common-phase}
For fixed $b>0$ and $0<\rho<1$, coexistence is either possible for
every summable initial pair satisfying \eqref{eq:initial-positive}, or
impossible for every such pair.
\end{lemma}
\begin{proof}
Fix $2-p_\rho<q<1$. Suppose $D_b(f,g)=0$ with $\overline f,\overline g>0$.
By \eqref{eq:critical-gap}, it suffices to show that $D_b$ vanishes
for all such initial pairs.

First we find a zero of $D_b$ with both types positive at every site.
Given $\mathcal F_t$ at a fixed time $t$, the future process solves
\eqref{eq:sbm} from $(u_t,v_t)$, since the future Brownian increments are independent
of $\mathcal F_t$. By Lemma~\ref{lem:rate-order} with equal rates, the terminal
$q$th moment of the total mass is the same for all solutions from this pair.
Applying the identity for $J_q$ above \eqref{eq:critical-gap} to the
same conditional law gives
\[
 D_b(u_t,v_t)
 =\E\!\left[\overline S_\infty^q-J_q(\overline u_\infty,\overline v_\infty)
              \,\middle|\,\mathcal F_t\right].
\]
Thus $\E D_b(u_t,v_t)=D_b(f,g)=0$. Since $D_b\ge0$, Tonelli's theorem
gives $\int_0^1 D_b(u_t,v_t)\,\dd t=0$ almost surely.

To see when both types are positive at every site, fix $i\in\Z^d$.
By \eqref{eq:sbm},
\[
 0\le \frac1\varepsilon\int_0^1\one_{\{0\le u_s(i)<\varepsilon\}}\,\dd[u(i)]_s
 \le b\sup_{s\le1}v_s(i)\int_0^1\one_{\{0<u_s(i)<\varepsilon\}}\,\dd s
 \longrightarrow 0
 \qquad(\varepsilon\downarrow0).
\]
Hence the right local time of $u(i)$ at zero is zero. The noise coefficient
also vanishes when $u_s(i)=0$. Tanaka's formula for $u(i)=u(i)^+$
and \eqref{Delta} therefore give
\[
 0=\int_0^1\one_{\{u_s(i)=0\}}\,\dd u_s(i)
 =\frac1{2d}\int_0^1\one_{\{u_s(i)=0\}}
             \sum_{j:\,|j-i|=1}u_s(j)\,\dd s .
\]
The same holds for $v$. Since the integrands are nonnegative and the
lattice is countable, almost surely, for almost every $s\in(0,1)$,
a zero at any site forces that type to vanish at all its neighbors,
and hence on the whole lattice. Both total masses stay positive on
an initial interval by continuity. On this interval we can therefore
choose a time at which $D_b(u_s,v_s)=0$ and $u_s(i),v_s(i)>0$ for
every $i$. Denote this pair by $(f_*,g_*)$.

We now vary $(f(i),g(i))$ at one site $i$, keeping all other masses
fixed. In the coordinates $(f(i),g(i))=(x,\rho x+\sqrt{1-\rho^2}\,y)$,
$D_i$ is the Laplacian. Write $\mathcal A_r$ for the average on a circle of
radius $r$ in these coordinates, with the closed disk inside the
transformed quadrant. By \eqref{eq:critical-pair-hessian},
$K_\varepsilon\ge \mathcal A_rK_\varepsilon$ at the center of the disk.
For a finite box $\Lambda$, take
$h_0=k_0=\one_\Lambda/(2\sqrt{1-\rho})$ and let $(h,k)$ have rate $b$.
The equal-rate identity in the proof of Lemma~\ref{lem:rate-order} gives
\[
 \E_{\rho,b;f,g}\!\left[
     \left(\varepsilon+\sum_{j\in\Lambda}S_T(j)\right)^q\right]
 =\E K_\varepsilon(f,g;h_T,k_T)
 \ge \mathcal A_r\E K_\varepsilon(f,g;h_T,k_T).
\]
Let $\Lambda\uparrow\Z^d$, then $\varepsilon\downarrow0$, and finally
$T\to\infty$, as in Lemma~\ref{lem:rate-order}. Since $K_\varepsilon\ge0$,
Fatou's lemma gives the same mean-value inequality for
$\E_{\rho,b;f,g}\overline S_\infty^q$. Subtracting the harmonic function
$J_q(\overline f,\overline g)$ gives
\[
 D_b(f,g)\ge \mathcal A_rD_b\ge0 .
\]
At any zero of $D_b$ in the open quadrant, the circle average is zero.
Continuity (Lemma~\ref{lem:rate-order}) then gives $D_b=0$ on every such
circle. Thus the zero set is both open and closed, and it contains the
point given by $(f_*,g_*)$.
It follows that the two masses at $i$ can be replaced by any positive
values while preserving $D_b=0$. This holds at any finite set of sites,
and continuity also allows zero values there.
For any prescribed $(f,g)$, take $(f,g)$ on a finite box and $(f_*,g_*)$
outside it. As the boxes increase to $\Z^d$, these pairs converge to
$(f,g)$ in $\ell^1\times\ell^1$. Continuity gives $D_b(f,g)=0$, as claimed.
\end{proof}

\begin{proof}[Proof of Theorem~\ref{thm:stability}\textup{(ii)}]
Fix $\cos(2\pi/(d+2))<\rho<1$ and take $2-p_\rho<q<1$ in
\eqref{eq:critical-gap}. By Lemma~\ref{lem:common-phase}, it suffices to
consider $u_0=v_0=\delta_0$. For $0<b'\le b$, Lemma~\ref{lem:rate-order}
gives
\[
 D_b(\delta_0,\delta_0)
 =\E_{\rho,b;\delta_0,\delta_0}\overline S_\infty^q-J_q(1,1)
 \le\E_{\rho,b';\delta_0,\delta_0}\overline S_\infty^q-J_q(1,1)
 =D_{b'}(\delta_0,\delta_0).
\]
Define
\begin{equation}\label{eq:critical-reference}
 b_c(d,\rho)=\sup\{b>0:D_b(\delta_0,\delta_0)>0\}.
\end{equation}
By the second-moment criterion following \eqref{eq:b2-def}, coexistence
is possible for $b<b_2/\rho$. By Lemma~\ref{lem:large-rate-noncoexistence},
it is impossible for $b>b^*(d,\rho)$. Hence \eqref{eq:critical-gap} gives
\[
 0<\frac{b_2}{\rho}\le b_c(d,\rho)\le b^*(d,\rho)<\infty .
\]
If $0<b<b_c(d,\rho)$, there is a $b'>b$ with
$D_{b'}(\delta_0,\delta_0)>0$, so $D_b(\delta_0,\delta_0)>0$ by
monotonicity. If $b>b_c(d,\rho)$, then $D_b(\delta_0,\delta_0)=0$ by
\eqref{eq:critical-reference}. By \eqref{eq:critical-gap} and
Lemma~\ref{lem:common-phase}, the same threshold separates coexistence from
non-coexistence for every initial pair satisfying \eqref{eq:initial-positive}.
These two cases determine $b_c(d,\rho)$ uniquely, proving \textup{(a)}.

To prove \textup{(b)}, fix $0<b<b_*$.
By Lemma~\ref{lem:pam-survival-lp}, choose $p\in(1,2)$ such that
$\sup_{t\ge0}\|\overline w_t^{\,b,\delta_0}\|_{L^p}<\infty$.
Since $p_\rho\downarrow1$ as $\rho\uparrow1$, we have $p_\rho\le p$
for all $\rho<1$ sufficiently close to one. For $u_0=v_0=\delta_0$,
we have $S_0=2\delta_0$. Proposition~\ref{prop:pam-comparison} and
linearity of \eqref{PAM} give
\[
 \sup_{t\ge0}\|\overline S_t\|_{L^{p_\rho}}
 \le \sup_{t\ge0}\|\overline S_t\|_{L^p}
 \le \sup_{t\ge0}\|\overline w_t^{\,b,2\delta_0}\|_{L^p}
 = 2\sup_{t\ge0}\|\overline w_t^{\,b,\delta_0}\|_{L^p}<\infty .
\]
Proposition~\ref{prop:harmonic-criterion} now gives coexistence, so
$b\le b_c(d,\rho)$ for all $\rho<1$ sufficiently close to one.
Thus $\liminf_{\rho\uparrow1}b_c(d,\rho)\ge b$. Letting $b\uparrow b_*$, the result follows.
\end{proof}

\begin{proof}[Proof of Corollary~\ref{cor:beyond-second-moment}]
Let an initial pair satisfying \eqref{eq:initial-positive}
and $b\in(b_2,b_*)$ be fixed. By Theorem~\ref{thm:stability}\textup{(ii)(b)}
and $b\rho\to b$ as $\rho\uparrow1$, we have $b<b_c(d,\rho)$ and $b\rho>b_2$
for all $\rho<1$ sufficiently close to one. The first inequality gives
coexistence by Theorem~\ref{thm:stability}\textup{(ii)(a)}. To prove
\eqref{eqlimit} we show that $b\rho\ge b_2$ suffices for both second
moments to diverge.

 By \cite[Proposition~3.2]{BDE11}, $\overline u$ and $\overline v$ are
	square-integrable martingales on every finite time interval. Hence, by
	\eqref{eq:mass-brackets},
	\beqnn
	\E[\overline u_t^2]-\overline u_0^2
	=\E[\overline v_t^2]-\overline v_0^2
	=b\int_0^t \E\ip{u_s}{v_s}\,\dd s.
	\eeqnn
	It therefore suffices to show that the integral on the right diverges
	as $t\to\infty$.
Fix $t>0$ and $i\in\Z^d$. Notice that $p_{t-r}(i,j)\le1$ and
$\int_0^t\E\ip{u_r}{v_r}\,\dd r<\infty$. By \eqref{mild} and the
corresponding formula for $v$, we obtain
\beqnn
\E[u_t(i)v_t(i)]
=(P_tu_0)(i)(P_tv_0)(i)
+b\rho\int_0^t\sum_j p_{t-r}(i,j)^2
\E[u_r(j)v_r(j)]\,\dd r.
\eeqnn
By symmetry and the semigroup property,
$\sum_i p_s(i,j)^2=p_{2s}(j,j)=p_{2s}(0,0)$.
Summing over $i$, we obtain
\beqnn
\E\ip{u_t}{v_t}
=\ip{P_tu_0}{P_tv_0}
+b\rho\int_0^t p_{2(t-r)}(0,0)\,\E\ip{u_r}{v_r}\,\dd r.
\eeqnn
Suppose that $\int_0^\infty \E\ip{u_t}{v_t}\,\dd t<\infty$.
	Integrating the last identity over $t\in(0,\infty)$ and applying
	Tonelli's theorem, we obtain from \eqref{eq:b2-def}
	\beqnn
	\int_0^\infty \ip{P_tu_0}{P_tv_0}\,\dd t
	=\left(1-\frac{b\rho}{b_2}\right)
	\int_0^\infty \E\ip{u_t}{v_t}\,\dd t.
	\eeqnn
	The left-hand side is strictly positive by \eqref{eq:initial-positive}
	and the strict positivity of $p_t(i,j)$ for $t>0$, whereas the
	right-hand side is nonpositive since $b\rho\ge b_2$. Hence $\int_0^\infty \E\ip{u_t}{v_t}\,\dd t = \infty$ by this contradiction, and \eqref{eqlimit} holds.
\end{proof}

We conclude this section by characterizing the critical
rate in Theorem~\ref{thm:stability}\textup{(ii)(a)} in terms of the total
mass at finite times.
\begin{proposition}\label{prop:critical-entropy}
Suppose $\cos(2\pi/(d+2))<\rho<1$ and $u_0=v_0=\delta_0$.
Let $\alpha=\theta_\rho/2$ and
$C_\rho=\log(\cos\alpha)+\alpha\tan\alpha$. Then
\begin{equation}\label{eq:critical-entropy-rate}
 b_c(d,\rho)=\inf\left\{b>0:\sup_{T>0}
 \E_{\rho,b}\!\left[\frac{\overline S_T}{2}
        \log\frac{\overline S_T}{2}\right]=C_\rho\right\}.
\end{equation}
More precisely, with $0\log0=0$ and the integrand set to zero if
$\overline S_s=0$,
\begin{equation}\label{eq:critical-entropy-overlap}
 \E_{\rho,b}\!\left[\frac{\overline S_T}{2}\log\frac{\overline S_T}{2}\right]
 =\frac{b(1+\rho)}2\,\E_{\rho,b}\int_0^T
       \frac{\ip{u_s}{v_s}}{\overline S_s}\,\dd s .
\end{equation}
This quantity is nondecreasing in both $T$ and $b$. Its limit as
$T\to\infty$ is at most $C_\rho$, with strict inequality if and only
if coexistence is possible.
\end{proposition}

\begin{proof}
Apply It\^o's formula to
$(\overline S_t/2+\varepsilon)\log(\overline S_t/2+\varepsilon)$.
By \eqref{eq:sum-bracket-bound}, its drift equals
$b(1+\rho)\ip{u_t}{v_t}\,\dd t/[2(\overline S_t+2\varepsilon)]$.
The finite-time moment bound \eqref{eq:finite-time-maximal} justifies
taking expectations; dominated convergence on the left and monotone
convergence in the drift give \eqref{eq:critical-entropy-overlap}.
In particular the expectation is nondecreasing in $T$. To see
monotonicity in $b$, subtract $\E_{\rho,b}(\overline S_T/2)=1$ from the
normalized $q$th moments in Lemma~\ref{lem:rate-order}, divide by
$q-1<0$ and let $q\uparrow1$. Again \eqref{eq:finite-time-maximal}
justifies this limit.

For $s=x+y>0$ put $\varphi=\arg(e^{-\mathrm i\alpha}x+
e^{\mathrm i\alpha}y)$ and $F(v)=\log(\cos v)+v\tan v$.
Since the real part of this complex number is $s\cos\alpha$,
\eqref{eq:critical-harmonic-family} gives
\[
 2^{-q}J_q(x,y)
 =\left(\frac{s\cos\alpha}{2\cos\varphi}\right)^q
      \frac{\cos(q\varphi)}{\cos(q\alpha)} .
\]
Differentiate the finite-time martingale identity
$\E_{\rho,b}[2^{-q}J_q(\overline u_T,\overline v_T)]=2^{-q}J_q(1,1)$
at $q=1$ from the left. This is justified by
\eqref{eq:finite-time-maximal}: for $q$ near one the derivatives are
bounded by $C_\rho'(1+s^2)$, uniformly in $|\varphi|\le\alpha$.
Writing $\varphi_T$ for the angle of $(\overline u_T,\overline v_T)$,
with angle zero at the origin, we obtain
\[
 C_\rho-\E_{\rho,b}\!\left[\frac{\overline S_T}{2}
                     \log\frac{\overline S_T}{2}\right]
 =\E_{\rho,b}\!\left[\frac{\overline S_T}{2}
                 \{F(\alpha)-F(\varphi_T)\}\right].
\]
For $1<r<p_\rho$, $J_r(x,y)\ge c_{r,\rho}(x+y)^r$ by the angular
formula above. Applying Fatou's lemma to the nonnegative local
martingales $J_r(\overline u_t+\varepsilon,\overline v_t+\varepsilon)$
as $\varepsilon\downarrow0$ gives
$\sup_{t\ge0}\E_{\rho,b}\overline S_t^r\le J_r(1,1)/c_{r,\rho}$.
Hence the right-hand side passes to the terminal masses by uniform
integrability: its integrand is continuous, also at the origin, and
bounded by $C_\rho\overline S_T/2$. Since $F$ is even and
$F'(v)=v\sec^2v>0$ for $0<v\le\alpha$, the terminal integrand is
strictly positive exactly when both terminal masses are positive.
This proves the asserted equivalence, and Theorem~\ref{thm:stability}%
\textup{(ii)(a)} gives \eqref{eq:critical-entropy-rate}.
\end{proof}

\section{Proofs of Theorems~\ref{thm:large-rates}, \ref{thm:strong-endpoint} and
	Corollary~\ref{cor:large-exit-law}}
\label{sec:large-rates}

This section concerns two limits for the symbiotic branching model \eqref{eq:sbm}.
For fixed $\rho\in(0,1)$, we estimate the smaller of the two masses at each site as $b\to\infty$.
When both populations start at the same site, this estimate leads to
the joint limiting law of $(\overline u_\infty,\overline v_\infty)$.
For general initial states of finite mass, the terminal pair converges
as $\rho\uparrow1$ to that of the completely correlated model, uniformly
over $b\ge b_0$ for each $b_0>b_*$.
 We begin with an estimate of $\sum_i(u_t(i)\wedge v_t(i))$.

\begin{lemma}\label{lem:local-overlap}
Let $0<\rho<1$ and $b>0$. For every
$u_0,v_0\in\ell^1_+(\Z^d)$ and $t\ge0$, we have
\[
 \E_{\rho,b}\!\left[\sum_{i\in\Z^d}
              \bigl(u_t(i)\wedge v_t(i)\bigr)\right]
 \le \overline S_0\left(\tfrac12 e^{-(1+k)t}
               +\frac{2}{1+k}\bigl(1-e^{-(1+k)t}\bigr)\right),
\]
where $k=b(1-\rho)/2$.
\end{lemma}

\begin{proof}
	Define
	\[
	h(x,y)=
	\begin{cases}
		\dfrac{xy}{x+y}, & x,y\ge0,\ x+y>0,\\[4pt]
		0, & x=y=0.
	\end{cases}
	\]
	For $x,y\ge0$, we have $
	\tfrac12(x\wedge y)\le h(x,y)\le\tfrac14(x+y).$
	It therefore suffices to estimate
	$\E_{\rho,b}\sum_i h(u_t(i),v_t(i))$.

	Fix $i\in\Z^d$. By Lemma~\ref{lem:finite-moments}, we have
	\beqnn
	\E_{\rho,b}\int_0^t b\,u_s(i)v_s(i)\,\dd s
	\le \frac{bt}{4}\,
	\E_{\rho,b}\!\left[\sup_{0\le s\le t}\overline S_s^2\right]
	<\infty .
	\eeqnn
	Set $h_\varepsilon(x,y)=h(x+\varepsilon,y+\varepsilon)$ for $0<\varepsilon\le1$.
	By It\^o's formula, \eqref{eq:sbm} and taking expectations, we obtain
	\beqlb\label{Ito}
	\E_{\rho,b} h_\varepsilon(u_t(i),v_t(i))
	-h_\varepsilon(u_0(i),v_0(i))
	=\E_{\rho,b}\int_0^t \bigl(I_1(s,i)+I_2(s,i)\bigr)\,\dd s .
	\eeqlb
	where
	\beqnn
	I_1(s, i) = (\Delta u_s)(i)\,\partial_xh_\varepsilon
	+(\Delta v_s)(i)\,\partial_yh_\varepsilon
	\eeqnn
	and
	\beqnn
	I_2(s, i) = \frac b2\,u_s(i)v_s(i)
	\bigl(\partial_{xx}h_\varepsilon
	+2\rho\,\partial_{xy}h_\varepsilon
	+\partial_{yy}h_\varepsilon\bigr).
	\eeqnn
All derivatives are evaluated at $(u_s(i),v_s(i))$. Notice that $
	\partial_xh_\varepsilon(x,y)
	=\frac{(y+\varepsilon)^2}{(x+y+2\varepsilon)^2}$ and $\partial_yh_\varepsilon(x,y)
	=\frac{(x+\varepsilon)^2}{(x+y+2\varepsilon)^2}.$
	Moreover,
	\beqnn
	(x+\varepsilon)\partial_xh_\varepsilon(x,y)
	+(y+\varepsilon)\partial_yh_\varepsilon(x,y)
	=h_\varepsilon(x,y).
	\eeqnn
	Thus, by the definition \eqref{Delta} of $\Delta$,
	\beqlb\label{I1s}
		I_1(s,i)
		\ar=\ar \frac1{2d}\sum_{j:\,|j-i|=1}
		\bigl(u_s(j)\,\partial_xh_\varepsilon
		+v_s(j)\,\partial_yh_\varepsilon\bigr)
		-h_\varepsilon(u_s(i),v_s(i))
		+\varepsilon(\partial_xh_\varepsilon+\partial_yh_\varepsilon)\cr
		\ar\le\ar \frac1{2d}\sum_{j:\,|j-i|=1}S_s(j)
		-h_\varepsilon(u_s(i),v_s(i))+\varepsilon.
	\eeqlb
On the other hand, we have $	\partial_{xx}h_\varepsilon(x,y)
 =-\frac{2(y+\varepsilon)^2}{(x+y+2\varepsilon)^3},$ $\partial_{xy}h_\varepsilon(x,y)
  =\frac{2(x+\varepsilon)(y+\varepsilon)}
 {(x+y+2\varepsilon)^3}$ and $\partial_{yy}h_\varepsilon(x,y)
  =-\frac{2(x+\varepsilon)^2}{(x+y+2\varepsilon)^3}.$
It follows that
	\beqnn
		I_2(s,i)
		 =-\frac{b\,u_s(i)v_s(i)}{S_s(i)+2\varepsilon}
		\left[\frac{1-\rho}{2}
		+\frac{1+\rho}{2}
		\left(\frac{u_s(i)-v_s(i)}{S_s(i)+2\varepsilon}\right)^2\right]
		 \le -k\,\frac{u_s(i)v_s(i)}{S_s(i)+2\varepsilon}
	\eeqnn
	with $k=b(1-\rho)/2$. Since
	\[
	h_\varepsilon(x,y)-\frac{xy}{x+y+2\varepsilon}
	=\frac{\varepsilon(x+y+\varepsilon)}{x+y+2\varepsilon}
	\le\varepsilon,
	\]
	we obtain
	\beqlb\label{I2s}
	I_2(s,i)\le-k\,h_\varepsilon(u_s(i),v_s(i))+k\varepsilon .
	\eeqlb
	Combining \eqref{I1s} and \eqref{I2s}, we obtain
	\[
	I_1(s,i)+I_2(s,i)+(1+k)h_\varepsilon(u_s(i),v_s(i))
	\le \frac1{2d}\sum_{j:\,|j-i|=1}S_s(j)+(1+k)\varepsilon .
	\]
	Applying the integrating factor $e^{(1+k)t}$ in \eqref{Ito} and using
	this bound, we obtain
	\beqlb\label{he}
		\E_{\rho,b}h_\varepsilon(u_t(i),v_t(i))
		\ar\le\ar e^{-(1+k)t}h_\varepsilon(u_0(i),v_0(i))\cr
		\ar\ar\quad+\frac1{2d}\int_0^t e^{-(1+k)(t-s)}
		\sum_{j:\,|j-i|=1}\E_{\rho,b}S_s(j)\,\dd s
		+\varepsilon\bigl(1-e^{-(1+k)t}\bigr).
	\eeqlb
	By Tonelli's theorem and \cite[Proposition~3.2]{BDE11}, one sees that $\frac1{2d}\sum_i\sum_{j:\,|j-i|=1}\E_{\rho,b}S_s(j)
	=\E_{\rho,b}\overline S_s=\overline S_0.$
	Recall $h(x, y) \le \frac{1}{4}(x + y)$.
	For each fixed $i$, let $\varepsilon\downarrow0$ in \eqref{he}
	by dominated convergence. Summing the resulting inequality over
	$i\in\Z^d$, we obtain
	\beqnn
	\E_{\rho,b}\sum_i h(u_t(i),v_t(i))
	\ar\le\ar  e^{-(1+k)t}\sum_i h(u_0(i),v_0(i))
	+\frac{\overline S_0}{1+k}\bigl(1-e^{-(1+k)t}\bigr)\cr
	\ar\le\ar \frac{1}{4} e^{-(1+k)t} \overline{S}_0 + \frac{\overline S_0}{1+k}\bigl(1-e^{-(1+k)t}\bigr).
	\eeqnn
    The result follows since $\frac{1}{2}(x\wedge y) \le h(x, y)$.
\end{proof}

\begin{proof}[Proof of Theorem~\ref{thm:large-rates}]
By Lemma~\ref{lem:local-overlap},
for fixed $\rho \in (0, 1)$ and every $t_0>0$, we have
\beqnn
 \sup_{t\ge t_0}\E\sum_i(u_t(i)\wedge v_t(i))
 \le \overline S_0\left(\tfrac12 e^{-(1+k)t_0}+\frac{2}{1+k}\right) = O(b^{-1})
\eeqnn
since $k=b(1-\rho)/2$. Now suppose that both populations start at $z$. Since $\overline u$ and $\overline v$ are nonnegative martingales,
$(\overline u_t\wedge\overline v_t)_{t\ge0}$ is a nonnegative
supermartingale. Hence by Fatou's lemma, for every $t\ge0$,
\beqlb\label{eq1205}
\E_{\rho,b}[\overline u_\infty\wedge\overline v_\infty]
 \le \E_{\rho,b}[\overline u_t\wedge\overline v_t] \le \E_{\rho,b}[u_t(z)\wedge v_t(z)] + \E_{\rho,b}\!\left[\sum_{i\ne z}S_t(i)\right].
\eeqlb
Taking expectations in \eqref{mild} with $s=t$ and in the
corresponding formula for $v$, we obtain
$\E_{\rho,b}[S_t(i)]=\overline S_0 p_t(z,i)$. Since the walk has total jump rate one, the probability of at least
one jump by time $t$ is $1-e^{-t}$, so $1-p_t(z,z)\le 1-e^{-t}\le t$. It follows that $\E_{\rho,b}[\sum_{i\ne z}S_t(i)]
=\overline S_0(1-p_t(z,z))\le\overline S_0 t.$ Recall that $k=b(1-\rho)/2$ with $\rho \in (0, 1)$ fixed. Applying Lemma~\ref{lem:local-overlap} in \eqref{eq1205} with $t=\log(1+k)/(1+k)$, we obtain
\beqnn
 \E_{\rho,b}[\overline u_\infty\wedge\overline v_\infty]
\ar\le\ar \overline S_0\left(\tfrac12 e^{-(1+k)t}
+\frac{2}{1+k}+t\right)\cr
\ar\le\ar \overline S_0\,\frac{5/2+\log(1+k)}{1+k}
=O\!\left(\frac{\log b}{b}\right)
\eeqnn
as $b\to\infty$. The result follows.
\end{proof}

\begin{proof}[Proof of Corollary~\ref{cor:large-exit-law}]
	Fix $\rho\in(0,1)$. We first record a time-change representation
	valid for every $b>0$ and every initial pair satisfying
	\eqref{eq:initial-positive}. By \cite[Proposition~3.2]{BDE11}, $\overline u$ and $\overline v$
	are continuous nonnegative square-integrable martingales with $	Q_t:=[\overline u]_t=[\overline v]_t$ and $[\overline u,\overline v]_t=\rho Q_t.$
	By the Brownian time change in
	\cite[Lemma~4.2 and Remark~4.3]{BDE11}, on a possibly enlarged
	probability space there is a planar Brownian motion $B$ as in the
	statement such that
	\[
	(\overline u_t,\overline v_t)=B_{Q_t},\qquad t\ge0.
	\]
Let $Q_\infty=\lim_{t\to\infty}Q_t$. Since $t\mapsto Q_t$ is continuous and nondecreasing  with $Q_0=0$, for every
$0\le s<Q_\infty$ there is a finite $t$ such that $Q_t=s$. If either total mass
	hits zero, it remains zero,
	and $Q$ is constant thereafter. Thus $B_s\in(0,\infty)^2$ for every
	$s<Q_\infty$, which implies that $Q_\infty\le\tau$. Since $\tau$ is bounded by the
	first time $B^1$ hits zero, it is almost surely finite. Letting
	$t\to\infty$ and using continuity of $B$, we obtain
	\begin{equation}\label{eq:terminal-brownian-clock}
		(\overline u_\infty,\overline v_\infty)=B_{Q_\infty},
		\qquad Q_\infty\le\tau \quad\text{almost surely}.
	\end{equation}
	Now suppose that both populations start at the same site. For
	$0<\delta<\overline u_0\wedge\overline v_0$, let $\tau_\delta:=\inf\{s\ge0:B_s^1\wedge B_s^2\le\delta\}.$
	On $\{\overline u_\infty\wedge\overline v_\infty\le\delta\}$,
	\eqref{eq:terminal-brownian-clock} implies
	$\tau_\delta\le Q_\infty\le\tau$. Hence, for every $\varepsilon>0$,
	\beqlb\label{eq12051}
		\P_{\rho,b}\bigl(|B_{Q_\infty}-B_\tau|>\varepsilon\bigr)
		\ar\le\ar \P_{\rho,b}
		\bigl(\overline u_\infty\wedge\overline v_\infty>\delta\bigr)
		+\P\!\left(\sup_{\tau_\delta\le s\le\tau}
		|B_s-B_\tau|>\varepsilon\right)\cr
		\ar\le\ar \frac1\delta\,
		\E_{\rho,b}[\overline u_\infty\wedge\overline v_\infty]
		+\P\!\left(\sup_{\tau_\delta\le s\le\tau}
		|B_s-B_\tau|>\varepsilon\right).
	\eeqlb
	For fixed $\delta$, the first term tends to zero as $b\to\infty$
	by Theorem~\ref{thm:large-rates}. Since $\tau_\delta\uparrow\tau<\infty$ almost surely
	as $\delta\downarrow0$, by continuity of $B$, we have $\sup_{\tau_\delta\le s\le\tau}|B_s-B_\tau|
	\rightarrow0$ almost surely. Letting first $b\to\infty$ and then $\delta\downarrow0$ in \eqref{eq12051}, we conclude
	that $\P_{\rho,b}(|B_{Q_\infty}-B_\tau|>\varepsilon) \to 0$. Since $B_\tau$ has
	the same law for every $b$, \eqref{eq:terminal-brownian-clock} yields
	the asserted convergence in distribution.
\end{proof}

For Theorem~\ref{thm:strong-endpoint}, we first establish continuity of
the total masses at a fixed time as the correlation tends to one and
the branching rate tends to a finite positive limit.

\begin{lemma}\label{lem:endpoint-finite-time}
	Fix $u_0,v_0\in\ell^1_+(\Z^d)$ satisfying \eqref{eq:initial-positive}.
	Suppose that $\rho_\ell\in(0,1)$ and $b_\ell>0$ satisfy $\rho_\ell\to1$ and $b_\ell\to b\in(0,\infty)$ as $\ell\to\infty.$
	Then, for every $T<\infty$,
	\beqnn
		(\overline u_T,\overline v_T)_{\rho_\ell,b_\ell}
		\Longrightarrow
		(\overline u_T,\overline v_T)_{1,b}
		\qquad\text{as }\ell\to\infty.
	\eeqnn
\end{lemma}

\begin{proof}
	Fix $i\in\Z^d$ and $0\le s<t\le T$. By \eqref{eq:sbm}, we have
	\[
	u_t(i)-u_s(i)
	=\int_s^t(\Delta u_r)(i)\,\dd r
	+\int_s^t\sqrt{b_\ell u_r(i)v_r(i)}\,\dd B_r^1(i).
	\]
	For the drift term, it follows from H\"older's inequality and
	$|(\Delta u_r)(i)|\le\overline S_r$ that
	\beqnn
		\E_{\rho_\ell,b_\ell}
		\left|\int_s^t(\Delta u_r)(i)\,\dd r\right|^4
		\le (t-s)^3\int_s^t
		\E_{\rho_\ell,b_\ell}|(\Delta u_r)(i)|^4\,\dd r \le (t-s)^4\,
		\E_{\rho_\ell,b_\ell}\!\left[\sup_{0\le r\le T}\overline S_r^4\right].
	\eeqnn
	 For the stochastic integral, the Burkholder--Davis--Gundy and Cauchy--Schwarz inequalities give
	\begin{align*}
		\E_{\rho_\ell,b_\ell}
		\left|\int_s^t\sqrt{b_\ell u_r(i)v_r(i)}\,\dd B_r^1(i)\right|^4
		&\le C b_\ell^2\,\E_{\rho_\ell,b_\ell}
		\left(\int_s^t u_r(i)v_r(i)\,\dd r\right)^2\\
		&\le C b_\ell^2(t-s)\int_s^t
		\E_{\rho_\ell,b_\ell}\!\left[u_r(i)^2v_r(i)^2\right]\,\dd r\\
		&\le C b_\ell^2(t-s)^2\,
		\E_{\rho_\ell,b_\ell}\!\left[\sup_{0\le r\le T}\overline S_r^4\right],
	\end{align*}
	where the last inequality follows from
	$u_r(i)v_r(i)\le\overline S_r^2/4$.
	The same estimates hold for $v_t(i)-v_s(i)$. Using
	$|a+c|^4\le8(|a|^4+|c|^4)$, $\sup_\ell b_\ell<\infty$ and
	Lemma \ref{lem:finite-moments}, we obtain
	\beqnn
	\sup_\ell\E_{\rho_\ell,b_\ell}
	\left[|u_t(i)-u_s(i)|^4+|v_t(i)-v_s(i)|^4\right]
	\ar\le\ar C_T\bigl((t-s)^4+(t-s)^2\bigr)\cr
	\ar\le\ar C_T(1+T^2)(t-s)^2 .
	\eeqnn
	Thus the laws of $(u(i),v(i))$ are tight in $C([0,T],\R^2)$
	for each $i$.

On the other hand, by \eqref{eq:sbm}, \eqref{Delta} and the product rule, for $0\le s\le T$,
\begin{align*}
	e^s S_s(i)
	&= S_0(i)
	+\frac1{2d}\int_0^s e^r\sum_{j:\,|j-i|=1}S_r(j)\,\dd r\\
	&\quad+\int_0^s e^r\sqrt{b_\ell u_r(i)v_r(i)}
	\bigl(\dd B_r^1(i)+\dd B_r^2(i)\bigr).
\end{align*}
By the above and Lemma \ref{lem:finite-moments}, one can check that
$(e^sS_s(i))_{0\le s\le T}$ is a nonnegative submartingale.
Fix $0<R<n$ and $\eta>0$.
By $e^s\ge1$ and Doob's maximal inequality,
\beqnn
	 \P_{\rho_\ell,b_\ell}\!\left(
	\sup_{0\le s\le T}\sum_{R<|i|\le n}S_s(i)>\eta\right)\ar\le\ar
	\P_{\rho_\ell,b_\ell}\!\left(
	\sup_{0\le s\le T}\sum_{R<|i|\le n}e^sS_s(i)>\eta\right)\cr
	\ar\le\ar \frac{e^T}{\eta}
	\sum_{R<|i|\le n}\E_{\rho_\ell,b_\ell}S_T(i)
	=\frac{e^T}{\eta}\sum_{R<|i|\le n}(P_TS_0)(i).
\eeqnn
Notice that $\sum_i(P_TS_0)(i)=\overline S_0<\infty$.
Letting $n\to\infty$, we obtain
\beqnn
\sup_\ell\P_{\rho_\ell,b_\ell}\!\left(
\sup_{0\le s\le T}\sum_{|i|>R}S_s(i)>\eta\right)
\le \frac{e^T}{\eta}\sum_{|i|>R}(P_TS_0)(i)
\rightarrow0
\qquad\text{as }R\to\infty.
\eeqnn
Notice that $
\sum_{|i|>R}|u_s(i)|+\sum_{|i|>R}|v_s(i)|
=\sum_{|i|>R}S_s(i)$ at time $s$. By the above, one can check that the laws of $(u,v)$ are tight in $C([0,T],\ell^1(\Z^d)\times\ell^1(\Z^d))$.

For $w=u,v$ and $i\in\Z^d$, write
\[
L_t^w(i)=w_t(i)-w_0(i)-\int_0^t(\Delta w_s)(i)\,\dd s .
\]
We first show that the two martingale parts coincide in the limit.
By \eqref{eq:sbm},
\[
[L^u(i)-L^v(i)]_t
=2b_\ell(1-\rho_\ell)\int_0^t u_s(i)v_s(i)\,\dd s .
\]
Hence, by Doob's $L^2$ inequality and Lemma \ref{lem:finite-moments},
\begin{align*}
	\E_{\rho_\ell,b_\ell}\!\left[
	\sup_{0\le t\le T}|L_t^u(i)-L_t^v(i)|^2\right]
	&\le 8b_\ell(1-\rho_\ell)
	\int_0^T \E_{\rho_\ell,b_\ell}[u_s(i)v_s(i)]\,\dd s\\
	&\le C_T(1-\rho_\ell)\longrightarrow0
	\qquad\text{as }\ell\to\infty .
\end{align*}
Since $L^u(i)$ and $L^v(i)$ are continuous functions of the paths
at $i$ and its neighbours, it follows that under every subsequential
limit, $L_t^u(i)=L_t^v(i)$ for any $0\le t\le T$ and $i\in\Z^d$ almost surely.
It remains to identify $L^u(i)$. Along any convergent subsequence
of $(u,v)$, we may pass to a further subsequence for which convergence
holds jointly with $(B^1(i))_{i\in\Z^d}$, since the law of this
Brownian family does not depend on $\ell$. Under
$\P_{\rho_\ell,b_\ell}$, $L_t^u(i)$ and
\beqnn
	(L_t^u(i))^2-b_\ell\int_0^t u_s(i)v_s(i)\,\dd s,\quad
L_t^u(i)B_t^1(i)-\int_0^t\sqrt{b_\ell u_s(i)v_s(i)}\,\dd s
\eeqnn
 are martingales. Since $b_\ell\to b$, the three displayed processes converge jointly
 with every finite collection of coordinate paths along the chosen
 subsequence. At each fixed time, their values are uniformly integrable
 by \eqref{eq:finite-time-maximal} and the Brownian fourth-moment bound.
 By \cite[Theorem~5.3]{Whitt07}, the limiting processes are therefore
 martingales with respect to the filtration generated jointly with any
 such finite collection. A monotone class argument extends this
 conclusion to the full joint filtration.
 Applying the same argument to $B_t^1(i)$ and
$B_t^1(i)B_t^1(j)-\one_{\{i=j\}}t$ shows that both are martingales
in the joint limiting filtration, by the Brownian fourth-moment bound.
By L\'evy's characterization, every finite subfamily of the limiting
$B^1(i)$ is a standard multidimensional Brownian motion in this filtration.
In particular, under the limiting law, we have $
[L^u(i)]_t=b\int_0^t u_s(i)v_s(i)\,\dd s$ and $[L^u(i),B^1(i)]_t=\int_0^t\sqrt{b\,u_s(i)v_s(i)}\,\dd s.$
It follows that
\beqnn
L_t^u(i)-\int_0^t\sqrt{b\,u_s(i)v_s(i)}\,\dd B_s^1(i)
\eeqnn
is a continuous martingale starting at zero with zero quadratic
variation. Therefore,
\[
L_t^u(i)=L_t^v(i)
=\int_0^t\sqrt{b\,u_s(i)v_s(i)}\,\dd B_s^1(i),
\qquad 0\le t\le T .
\]
Thus every subsequential limit solves \eqref{eq:sbm} with parameters
$(1,b)$. Since continuous $\ell^1$ paths are continuous in the
tempered state space of \cite[Proposition~1.2]{GM24}, uniqueness
in law identifies the limit as the completely correlated model. The result follows.
\end{proof}

\begin{proof}[Proof of Theorem~\ref{thm:strong-endpoint}]
	Fix $b_0>b_*$ and $0<q<1$. Let $Y_t=\overline u_t\wedge\overline v_t$ and $D_t=\overline u_t-\overline v_t$ for $t\in[0,\infty]$.	Since $\overline u_\infty=Y_\infty+D_\infty^+$ and $\overline v_\infty=Y_\infty+(-D_\infty)^+$, we have
	\beqlb\label{eq12052}
	|\overline u_\infty-D_0^+|^q
	+|\overline v_\infty-(-D_0)^+|^q
	\le 2Y_\infty^q+2|D_\infty-D_0|^q .
	\eeqlb
	It suffices to control $Y_\infty$ and $D_\infty-D_0$.

	We first prove that
	\begin{equation}\label{eq:strong-endpoint}
		\lim_{\rho\uparrow1}\sup_{b\ge b_0}
		\E_{\rho,b}Y_\infty^q=0 .
	\end{equation}
Since $p_\rho\to1$ as $\rho\uparrow1$, the explicit upper bound
\eqref{eq:sufficient-large-rate} satisfies $b^*(d,\rho)\to d$.
Choose $K>b_0\vee d$. For $\rho<1$ sufficiently close to one,
$\rho>\cos(2\pi/(d+2))$ and $b^*(d,\rho)<K$. For every $b\ge K$
we then have $b>b^*(d,\rho)$, so Lemma~\ref{lem:large-rate-noncoexistence}
gives $Y_\infty=0$ almost surely.
	It remains to prove \eqref{eq:strong-endpoint} for $b\in[b_0,K]$.
	Suppose \eqref{eq:strong-endpoint} does not hold. Then there exist $\eta>0$, $\rho_\ell\to1$ and
	$b_\ell\in[b_0,K]$ such that $\E_{\rho_\ell,b_\ell}Y_\infty^q\ge\eta$ for every $\ell$.
	Passing to a subsequence, we may assume that $b_\ell\to b\in[b_0,K]$
	as $\ell\to\infty$.
	By \cite[Proposition~3.2]{BDE11}, $\overline u$ and $\overline v$
	are nonnegative martingales. Since $(x,y)\mapsto(x\wedge y)^q$ is
	concave on $[0,\infty)^2$, $(Y_t^q)_{t\ge0}$ is a nonnegative
	supermartingale. Thus, by Fatou's lemma, for every $T<\infty$,
	we have $\E_{\rho_\ell,b_\ell}Y_\infty^q
	\le \E_{\rho_\ell,b_\ell}Y_T^q.$
	Moreover, under each of the laws $\P_{\rho_\ell,b_\ell}$ and $\P_{1,b}$, for every $T\ge0$, it follows that
	$\E\bigl[(Y_T^q)^{1/q}\bigr]
	=\E Y_T
	\le \overline u_0\wedge\overline v_0.$
	Since $1/q>1$, the family of $Y_T^q$ is uniformly integrable. By Lemma~\ref{lem:endpoint-finite-time},
	\[
	\eta
	\le \limsup_{\ell\to\infty}\E_{\rho_\ell,b_\ell}Y_\infty^q
	\le \lim_{\ell\to\infty}\E_{\rho_\ell,b_\ell}Y_T^q
	=\E_{1,b}Y_T^q .
	\]
	As $b\ge b_0>b_*$, \cite[Theorem~1.6(ii)]{GM24} gives
	$Y_T\to0$ almost surely under $\P_{1,b}$ as $T\to\infty$.
	 By the same uniform integrability, $\E_{1,b}Y_T^q\to0$.
	This contradicts $\eta>0$ and proves \eqref{eq:strong-endpoint}.

	We next estimate $D_\infty-D_0$. By \eqref{eq:mass-brackets}, we have $[D]_T
	=[\overline u]_T+[\overline v]_T
	-2[\overline u,\overline v]_T
	=2(1-\rho)[\overline u]_T.$
By Doob's maximal inequality for the
nonnegative martingale $\overline u$, we have
\beqnn
	\E_{\rho,b}\!\left[\sup_{0\le t\le T}\overline u_t^q\right]
	\ar=\ar \int_0^\infty qx^{q-1}
	\P_{\rho,b}\!\left(\sup_{0\le t\le T}\overline u_t>x\right)\,\dd x\cr
	\ar\le\ar \int_0^\infty qx^{q-1}
	\left(1\wedge\frac{\overline u_0}{x}\right)\,\dd x
	=\frac{\overline u_0^q}{1-q}.
\eeqnn
By this bound and the Burkholder--Davis--Gundy inequality, we obtain
	\beqnn
		\E_{\rho,b}|D_T-D_0|^q
		\ar\le\ar C_q\,\E_{\rho,b}[D]_T^{q/2} \le C_q(1-\rho)^{q/2}
		\E_{\rho,b}\!\left[
		\sup_{0\le t\le T}|\overline u_t-\overline u_0|^q\right]\cr
		\ar\le\ar C_q(1-\rho)^{q/2}\overline u_0^q .
	\eeqnn
	Letting $T\to\infty$ and applying Fatou's lemma yields
	\beqlb
	\sup_{b>0}\E_{\rho,b}|D_\infty-D_0|^q
	\le C_q(1-\rho)^{q/2}\overline u_0^q \rightarrow 0
	\eeqlb
	as $\rho \rightarrow 1$. Together with \eqref{eq12052} and \eqref{eq:strong-endpoint}, this proves \eqref{eq:strong-endpoint-pair}.
\end{proof}

\medskip
\indent\textbf{\textit{AI statement.}}\enspace
The authors used frontier AI models to explore mathematical ideas,
work through derivations and examine individual steps in the proofs.
They also used these tools to improve the exposition and check the
consistency of the notation and references. The authors have checked
and revised the arguments and take full responsibility for the final
manuscript.


\begin{thebibliography}{99}

\bibitem{AD11}
F.~Aurzada and L.~D\"oring,
Intermittency and ageing for the symbiotic branching model,
\emph{Ann. Inst. Henri Poincar\'e Probab. Stat.}
\textbf{47} (2011), no.~2, 376--394.

\bibitem{AM25}
E.~Avneri and L.~Mytnik,
Uniqueness and longtime behavior of the completely positively correlated
symbiotic branching model, preprint, arXiv:2504.04792 (2025).

\bibitem{BGdH10}
M.~Birkner, A.~Greven and F.~den Hollander,
Quenched large deviation principle for words in a letter sequence,
\emph{Probab. Theory Related Fields} \textbf{148} (2010), nos.~3--4, 403--456.

\bibitem{BGdH11}
M.~Birkner, A.~Greven and F.~den Hollander,
Collision local time of transient random walks and intermediate phases
in interacting stochastic systems,
\emph{Electron. J. Probab.} \textbf{16} (2011), paper no.~20, 552--586.

\bibitem{BS10}
M.~Birkner and R.~Sun,
Annealed vs quenched critical points for a random walk pinning model,
\emph{Ann. Inst. Henri Poincar\'e Probab. Stat.}
\textbf{46} (2010), no.~2, 414--441.

\bibitem{BS11}
M.~Birkner and R.~Sun,
Disorder relevance for the random walk pinning model in dimension 3,
\emph{Ann. Inst. Henri Poincar\'e Probab. Stat.}
\textbf{47} (2011), no.~1, 259--293.

\bibitem{BDE11}
J.~Blath, L.~D\"oring and A.~Etheridge,
On the moments and the interface of the symbiotic branching model,
\emph{Ann. Probab.} \textbf{39} (2011), no.~1, 252--290.

\bibitem{CM94}
R.~A.~Carmona and S.~A.~Molchanov,
\emph{Parabolic Anderson Problem and Intermittency},
Mem. Amer. Math. Soc. \textbf{108} (1994), no.~518.

\bibitem{DEFMPX02a}
D.~A.~Dawson, A.~M.~Etheridge, K.~Fleischmann, L.~Mytnik,
E.~A.~Perkins and J.~Xiong,
Mutually catalytic branching in the plane: finite measure states,
\emph{Ann. Probab.} \textbf{30} (2002), no.~4, 1681--1762.

\bibitem{DEFMPX02b}
D.~A.~Dawson, A.~M.~Etheridge, K.~Fleischmann, L.~Mytnik,
E.~A.~Perkins and J.~Xiong,
Mutually catalytic branching in the plane: infinite measure states,
\emph{Electron. J. Probab.} \textbf{7} (2002), paper no.~15, 1--61.

\bibitem{DP98}
D.~A.~Dawson and E.~A.~Perkins,
Long-time behavior and coexistence in a mutually catalytic branching model,
\emph{Ann. Probab.} \textbf{26} (1998), no.~3, 1088--1138.

\bibitem{DM12}
L.~D\"oring and L.~Mytnik,
\href{https://alea.impa.br/articles/v9/09-01.pdf}{Mutually catalytic branching
processes and voter processes with strength of opinion},
\emph{ALEA Lat. Am. J. Probab. Math. Stat.} \textbf{9} (2012), no.~1, 1--51.

\bibitem{DM13}
L.~D\"oring and L.~Mytnik,
Longtime behavior for mutually catalytic branching with negative
correlations, in \emph{Advances in Superprocesses and Nonlinear PDEs}
(J.~Engl\"ander and B.~Rider, eds.), Springer Proc. Math. Stat.,
vol.~38, Springer, Boston, MA, 2013, pp.~93--111.

\bibitem{EF04}
A.~M.~Etheridge and K.~Fleischmann,
Compact interface property for symbiotic branching,
\emph{Stochastic Process. Appl.} \textbf{114} (2004), no.~1, 127--160.

\bibitem{FX01}
K.~Fleischmann and J.~Xiong,
A cyclically catalytic super-Brownian motion,
\emph{Ann. Probab.} \textbf{29} (2001), no.~2, 820--861.

\bibitem{GM24}
P.~K.~Gl\"ode and L.~Mytnik,
Longtime behavior of the completely positively correlated symbiotic
branching model,
\emph{Electron. J. Probab.} \textbf{29} (2024), paper no.~129, 1--21.

\bibitem{GdH07}
A.~Greven and F.~den Hollander,
Phase transitions for the long-time behavior of interacting diffusions,
\emph{Ann. Probab.} \textbf{35} (2007), no.~4, 1250--1306.

\bibitem{GKW02}
A.~Greven, A.~Klenke and A.~Wakolbinger,
Interacting diffusions in a random medium: comparison and longtime behavior,
\emph{Stochastic Process. Appl.} \textbf{98} (2002), no.~1, 23--41.

\bibitem{JFM26}
A.~Jamchi Fugenfirov and L.~Mytnik,
Branching particle systems with mutually catalytic interactions,
\emph{Adv. Appl. Probab.} \textbf{58} (2026), no.~3, 1025--1062.

\bibitem{Junk2022}
S.~Junk,
New characterization of the weak disorder phase of directed polymers
in bounded random environments,
\emph{Comm. Math. Phys.} \textbf{389} (2022), no.~2, 1087--1097.

\bibitem{KM10}
A.~Klenke and L.~Mytnik,
Infinite rate mutually catalytic branching,
\emph{Ann. Probab.} \textbf{38} (2010), no.~4, 1690--1716.

\bibitem{KM12}
A.~Klenke and L.~Mytnik,
Infinite rate mutually catalytic branching in infinitely many colonies:
the longtime behavior,
\emph{Ann. Probab.} \textbf{40} (2012), no.~1, 103--129.

\bibitem{K16}
W.~K\"onig,
\emph{The Parabolic Anderson Model: Random Walk in Random Potential},
Pathways in Mathematics, Birkh\"auser, Cham, 2016.

\bibitem{LL10}
G.~F.~Lawler and V.~Limic,
\emph{Random Walk: A Modern Introduction},
Cambridge Studies in Advanced Mathematics, vol.~123,
Cambridge University Press, Cambridge, 2010.

\bibitem{S58}
F.~Spitzer,
Some theorems concerning 2-dimensional Brownian motion,
\emph{Trans. Amer. Math. Soc.} \textbf{87} (1958), no.~1, 187--197.

\bibitem{Whitt07}
W.~Whitt,
Proofs of the martingale FCLT,
\emph{Probab. Surv.} \textbf{4} (2007), 268--302.

\end{thebibliography}
\end{document}